\documentclass[11pt,a4paper]{article}
\usepackage[margin=1in]{geometry}
\usepackage[T1]{fontenc}
\usepackage{lmodern}
\usepackage{microtype}
\RequirePackage{amsthm,amsmath,amsfonts,amssymb}
\RequirePackage[authoryear]{natbib}
\RequirePackage{graphicx,tikz}
\RequirePackage[colorlinks,citecolor=blue,urlcolor=blue,linkcolor=blue]{hyperref}
\theoremstyle{plain}
\newtheorem{theorem}{Theorem}
\newtheorem{proposition}{Proposition}
\newcommand{\E}{\mathbb E}
\newcommand{\R}{\mathbb R}
\newcommand{\Pfin}{\mathcal P_f}
\newcommand{\M}{\mathsf M}
\newcommand{\ind}{\mathbf 1}
\newcommand{\law}{\operatorname{Law}}
\newcommand{\KL}{\operatorname{KL}}
\newcommand{\W}{W_{1,d}}
\numberwithin{equation}{section}
\begin{document}
\title{Shannon and Relative Entropy as Optimal Transport Distances: A Partial Matching Perspective}
\author{Rami V. Tabri\thanks{Department of Econometrics and Business Statistics, Monash University, Melbourne, Australia. Email: \href{mailto:rami.tabri@monash.edu}{rami.tabri@monash.edu}.}}
\date{December 2026}
\maketitle
\begin{abstract}
Observing an outcome restricts the probability mass compatible with what is observed. How should successive reductions in this mass be measured? I approach this question through partial optimal transport. The resulting geometry explains the logarithmic measurement and arithmetic aggregation of information in Shannon entropy, with the grouping property emerging as additivity of distances. The same geometry represents relative entropy as a Wasserstein distance. Experiments with equal relative entropy may nevertheless differ in their attainable testing risks. In a lifetime study where all inspection allocations
at a fixed sample size have equal relative entropy,
the geometry provides a criterion that selects a mixed
design with smaller integrated testing regret than
either pure design.
\end{abstract}

\section{Introduction}

Measures of information play an important role in statistics, both in
quantifying uncertainty about an experiment's outcome and in assessing
an experiment's ability to distinguish competing probability
distributions. The former is exemplified by the entropy introduced
by \citet{shannon1948} in his mathematical theory of communication,
and the latter by the information measure introduced by
\citet{kullbackleibler1951}, now commonly called relative entropy.
An important feature of these measures is that they summarize
information by a single number. However, experiments that are
equally informative in this sense need not be equally suitable
for a particular statistical purpose. The distinction between
the measurement of information and its value for statistical
decisions has long been a subject of investigation in the
literature on the comparison of experiments
\citep{blackwell1953,degroot1962,goel1979,reid2011}.

This distinction motivates investigating the geometry underlying
measures of information. Classical characterizations of Shannon
entropy impose requirements on a functional of the probability
distribution \citep{shannon1948,khinchin1957}; see also
\citet{csiszar2008}. Central to these characterizations is the
grouping property, which states that the uncertainty associated
with successive observations decomposes into the uncertainty
associated with the first observation and the expected conditional
uncertainty associated with the second. Such characterizations
explain the form of an information functional but do not, by
themselves, determine how to compare distributions or experiments
to which the functional assigns the same value. Can one instead
characterize a geometry from which entropy emerges as a distance
and use that geometry to investigate differences that entropy
alone does not reveal?

I address this question by starting from the observation that acquiring information
restricts the set of possible outcomes and, consequently, the
associated probability mass. Consider two independent fair coin
tosses. Observing heads on the first toss reduces the probability
mass compatible with the observation from one to one half;
observing heads on the second reduces it from one half to one
quarter. Although the absolute reductions differ, each observation
eliminates the same proportion of the mass available immediately
before it is made. This suggests placing measurement requirements
on distances between probability mass levels rather than directly
on an information functional.

I formalize this idea through partial optimal transport. Whereas entropy is often used to regularize optimal transport problems \citep{peyre2019}, here I use optimal transport to develop a geometry underlying entropy. Each possible observation defines a partial-matching problem in which probability mass compatible with the observation can be matched costlessly, while matching incompatible mass incurs a positive cost. The maximal amount of mass that can be matched costlessly thus defines a threshold, and successive observations yield nested matches. The properties of these matches motivate two measurement requirements that characterize a logarithmic metric between matching thresholds. Because the matching threshold depends on the outcome of the
experiment, it is itself a random variable. Measuring uncertainty
before an observation is made thus requires extending the
geometry to distributions of matching thresholds. I show that, under a mixture subadditivity requirement,
metrics compatible with the ground geometry necessarily
agree on stochastically comparable distributions. Shannon entropy then emerges as the distance from a distribution of matching thresholds to the benchmark of certainty, with its grouping property following from metric additivity. In particular, arithmetic aggregation follows from the geometry rather than being imposed on the information functional.

The same geometry provides a way of investigating information
distinguishability. Building on the partial-matching interpretation
of the Neyman--Pearson lemma in \citet{tabri2026np}, I associate
each binary statistical experiment with a distribution whose
Wasserstein distance from a common uninformative benchmark probability distribution equals
its relative entropy. A consequence of this geometric representation is that the
reduction in relative entropy under data processing is itself
a Wasserstein distance between the distributions associated
with the original and processed experiments. Moreover, this
representation gives a metric interpretation of the
information-sphere analogy in \citet{soofi1995}: experiments with
equal relative entropy lie on a common Wasserstein sphere but
need not occupy the same point. Their geometric separation reflects differences in attainable
testing risks. Exploiting these differences in experimental
design, however, requires more than replacing the uninformative
benchmark with an ideal design benchmark. I show that experiments
with equal relative entropy remain equidistant from the ideal
benchmark. Restricting the geometric comparison to the testing
problems of interest provides a way to distinguish among such
designs. In a lifetime study where relative entropy is identical across
all feasible inspection allocations at a fixed sample size, the resulting criterion
selects a mixed design whose integrated Bayes-risk regret is about
73\% smaller than that of the better of the two pure designs.

The geometry also permits a broader investigation of successive
observations and statistical operations. I establish simultaneous
optimality for finite chains of nested matching problems and show
that the corresponding ordered distributional comparisons admit
common optimal couplings and dual potentials. For partitions that
are not nested, I relate the distance between their matching-threshold
distributions to the variation of information. I also investigate
which features of Shannon entropy depend specifically on the
scale-neutral ground geometry, and which follow from the requirements
on distributional aggregation. This distinction relates the geometry
to Tsallis and R\'enyi entropies.

\subsection{Relation to the literature}\label{sec:literature}

The distinction between the measurement of individual reductions in matchable mass and their distributional aggregation relates this paper to several strands of literature. Classical axiomatic investigations characterize information functionals through requirements concerning, among other things, composition, refinement and continuity; see \citet{csiszar2008} for a survey. \citet{baez2011} characterize the information loss associated with measure-preserving maps through functoriality, convex linearity and continuity, while \citet{fullwood2021} develop a stochastic extension of this approach. For relative entropy, \citet{leinster2019} gives a characterization based on properties of the divergence itself. In contrast, I impose requirements on two metrics, one on mass levels and the other on their distributions. Additivity of information along successive observations is then a consequence of metric additivity, and arithmetic aggregation follows even though the distributional requirement is an inequality. The classical logarithmic functional equation is recovered in the process, with its multiplicative structure coming from the composition of maximal matches. The distinction between the ground metric and the aggregation requirement also provides a way to understand how alternative entropies arise when one of these requirements is changed.

The geometry on distributions of mass levels is related to the literature on compatible metric extensions. In particular, \citet{melleray2008} study norms extending a prescribed metric on the space of differences of finitely supported measures, and identify the Kantorovich--Rubinstein norm as the maximal compatible norm. My requirements do not restrict the distributional metric to be induced by a norm on differences of measures. The question of interest here is whether the choice among these metrics matters for a particular pair of distributions. The sharp lower and upper bounds below identify stochastic comparability as precisely the condition under which that choice is immaterial. For refinement, this connects to entropy-based metrics on partitions, including the variation of information studied by \citet{meila2007}. The present distance, however, compares distributions of matching thresholds, rather than partitions themselves. It may therefore contract the variation of information. \citet{lad2015} also investigate how information measures respond to refinement, introducing extropy as a complement to entropy. I instead retain Shannon entropy and examine the geometry through which its decomposition property arises.

The relationship with \citet{tabri2026ordinal} is particularly close at the level of distributional aggregation. In that paper, the measurement problem concerns changes between ordinal distributions. Norm inducibility, local consistency with a threshold-additive ground metric, and separability across distinct threshold coordinates characterize the weighted cumulative-distribution norm for arbitrary pairs of distributions. In the present paper, I do not impose norm inducibility or threshold separability. Instead, I characterize the comparisons for which a weaker mixture subadditivity requirement suffices to determine the distance. On a finite ordered support, the upper bound in Theorem~\ref{thm:aggregation} is the threshold-separable norm characterized in the ordinal setting; its coincidence with the lower bound depends on the signs of the cumulative discrepancies. Thus, the two measurement problems distinguish selecting a particular extension globally from identifying the pairs on which the choice of extension is immaterial.

There is a further distinction from the literature relating information geometry to optimal transport. For instance, \citet{amari2018} develop a geometry associated with entropy-relaxed transport that connects Wasserstein distance and relative entropy. Here the transport problems are not entropy-regularized. Moreover, the distributions between which the Wasserstein distance is measured are not the original probability distributions of observations. They are constructed from partial-matching problems and live on a common space of positive mass scales. This construction is important for comparing experiments that need not have the same observation space. As relative entropy is generally asymmetric in its original arguments, its representation as a metric distance in this paper should not be interpreted as making it a metric on those arguments.

A particularly close antecedent to the distributional construction for relative entropy is \citet[Section 5.3]{mu2021}. For mutually absolutely continuous hypotheses, the matching-profile distribution used here coincides in logarithmic coordinates with their perfected log-likelihood-ratio distribution. Their Theorem~3 characterizes Blackwell dominance by first-order stochastic dominance of these distributions, and the authors use this characterization to investigate comparisons of experiments in large samples and the role of R\'enyi divergences. My objective is different: I use a partial-matching representation of the same distributional object to develop a metric geometry, with the length measure characterized independently of relative entropy. Their order characterization, combined with the agreement result below, identifies Blackwell comparability as precisely the condition for metric agreement under their assumptions.

The statistical interpretation of the matching profiles is related to the classical comparison of experiments \citep{blackwell1953} and to the integral and variational representations of divergences and testing risks studied by \citet{reid2011}. In particular, the integral representation of relative entropy below is not a new divergence identity. It acquires a metric interpretation through a ground geometry that is characterized independently of relative entropy. The statistical use of this interpretation is closely related to the work of \citet{soofi1995} on information distinguishability; see also the broader discussion of information measures in statistics by \citet{ebrahimi2010}. Their information-sphere analogy acquires a metric interpretation here: the matching-profile distributions of equally distinguishable experiments can be separated within the characterized geometry. I use this separation to investigate the statistical differences that equal relative entropy does not reveal and to construct a design criterion when information distinguishability alone cannot rank the available experiments.

\section{The geometry of partial matching}\label{sec:partial}
\subsection{A partial transport problem}

Observing an event rules out incompatible elementary outcomes. To describe this restriction geometrically, I allow the amount of mass matched to the event to vary. The marginal transportation cost then identifies the transition from compatible to incompatible mass.

Let $(\Omega,\mathcal F,P)$ be a finite probability space and $A\in\mathcal F$ an event of probability $a=P(A)$. Fix an arbitrary target point $z\in\Omega$ and set the unit transportation cost to $c_A(\omega,z)=\ind_{A^c}(\omega)$. Mass in $A$ is transported costlessly; mass outside incurs unit cost. Following the partial transport formulation of \citet{figalli2010}, consider for $t\in[0,1]$
\begin{equation}\label{eq:partial}
 V_A(t)=\min_{\substack{\pi\geq0,\ \pi_1\leq P,\ \pi_2\leq\delta_z\\\pi(\Omega\times\{z\})=t}}\int c_A\,d\pi,
\end{equation}
where $\pi$ is a nonnegative measure on $\Omega\times\{z\}$, with marginals $\pi_1,\pi_2$; inequalities mean domination of measures. Unlike ordinary transport, only mass $t$ is transported. Because the target is a point mass, $\pi=\alpha\otimes\delta_z$ for a source submeasure $0\leq\alpha\leq P$, $\alpha(\Omega)=t$. Thus
\begin{equation}\label{eq:sub}
 V_A(t)=\min_{\substack{0\leq\alpha\leq P\\\alpha(\Omega)=t}}\alpha(A^c).
\end{equation}
This minimal value measures the mass necessarily drawn from
outside $A$. For $A=\{X=x\}$, pushing the source
forward by $X$ gives partial transport from $P_X$ to
$\delta_x$ with off-diagonal unit cost. Working on
$\Omega$ retains elementary outcomes for successive
observations.

How much mass can be matched costlessly, and what is
the cost of matching beyond this threshold? Let $M_A$
denote the maximal zero-cost matching threshold. The
following result answers both questions and gives a dual
representation of marginal transportation cost. Write
$u_+=\max\{u,0\}$.

\begin{proposition}\label{prop:partial}
For all $t\in[0,1]$,
 \begin{equation}\label{eq:hinge}
 V_A(t)=(t-a)_+.
\end{equation}
The maximal zero-cost mass is $M_A=a$, with unique source submeasure $\gamma_A=P|_A$, the restriction of $P$ to $A$. The value admits the dual representation
\begin{align}
 V_A(t)&=\sup_{\lambda\in\R}\{\lambda t-a\lambda_+
 -(1-a)(\lambda-1)_+\}\label{eq:dual1}\\
 &=\max_{0\leq\lambda\leq1}\lambda(t-a).\label{eq:dual2}
\end{align}
\end{proposition}
\begin{proof}
Write $u\wedge v=\min\{u,v\}$. For any feasible $\alpha$, $\alpha(A)\leq t\wedge a$, with equality attainable by drawing mass from $A$ before drawing mass from $A^c$. Hence $\alpha(A^c)=t-\alpha(A)\geq(t-a)_+$, with equality attainable. At $t=a$, the only zero-cost submeasure of mass $a$ dominated by $P$ is $P|_A$.

To obtain the dual, associate $\lambda\in\R$ with the mass constraint in \eqref{eq:sub}. The Lagrangian is
\[
 \mathcal L(\alpha,\lambda)=\lambda t+\int(\ind_{A^c}-\lambda)\,d\alpha.
\]
Retain $0\leq\alpha\leq P$ in the domain and write $r=d\alpha/dP$, so $0\leq r\leq1$ almost surely. Pointwise minimization over $r$ gives
\begin{align*}
 \inf_{0\leq\alpha\leq P}\mathcal L(\alpha,\lambda)
 &=\lambda t-\int(\lambda-\ind_{A^c})_+\,dP\\
 &=\lambda t-a\lambda_+-(1-a)(\lambda-1)_+.
\end{align*}
Strong duality for the feasible finite-dimensional linear program gives \eqref{eq:dual1}. For $\lambda<0$ the objective is at most its value at zero, and for $\lambda>1$ it is at most its value at one. On $[0,1]$ it equals $\lambda(t-a)$, giving \eqref{eq:dual2}.
\end{proof}

The multiplier $\lambda$ is the shadow price of additional transported mass: on $[0,1]$ it is optimally zero for $t<a$ and one for $t>a$, so $V_A'(t)=\ind\{t>a\}$ for almost every $t\in(0,1)$ with respect to Lebesgue measure. Complementary slackness gives a corresponding description of optimal plans. For a dual optimizer $\lambda$, the density $r=d\alpha/dP$ of any optimal source submeasure equals one where $c_A(\omega,z)<\lambda$ and zero where $c_A(\omega,z)>\lambda$. At equality, the density can take values in $[0,1]$ subject to the mass constraint. Thus all mass with cost below the shadow price is used and none with cost above it. The observation of $A$ therefore identifies the interval $(a,1]$ of costly additional matching. How should its length be measured?

\subsection{Nested matches and simultaneous optimality}\label{sec:nested}

To motivate a measure of the length of costly intervals,
I first investigate how these intervals relate to one another
when observations are made successively. Suppose $A\subseteq B$ with $0<a=P(A)\leq b=P(B)\leq1$. Such nested events arise when $B=\{X=x\}$ and $A=\{X=x,Y=y\}$ in successive observations. Their maximal matches satisfy $\gamma_A\leq\gamma_B\leq P$. Normalizing $\gamma_B$ gives $P_B=P|_B/b=P(\cdot\mid B)$. Under $P_B$, the maximal match to $A$ has source submeasure $P_B|_A$ and mass $M_{A\mid B}=a/b$. Returning to the original mass scale gives
\begin{equation}\label{eq:compose}
 \gamma_A=bP_B|_A,\qquad M_A=M_B M_{A\mid B}.
\end{equation}
Thus, successive maximal matches compose multiplicatively: the second match retains a proportion of the mass available after the first.

On $A$, $B\setminus A$, and $B^c$, the cost pairs
$(c_A,c_B)$ are $(0,0)$, $(1,0)$, and $(1,1)$,
respectively. Because both costs share this regional
ordering, matching mass in this order suggests a
common optimal plan. The following result establishes
simultaneous optimality and decomposes partial transport
values across successive observations.

\begin{proposition}\label{prop:nested}
Let $A\subseteq B$ and $b=P(B)>0$. There exists a family of source submeasures $\alpha_t$, $t\in[0,1]$, with $0\leq\alpha_t\leq P$, $\alpha_t(\Omega)=t$ and $\alpha_s\leq\alpha_t$ whenever $s\leq t$, such that $V_A(t)=\alpha_t(A^c)$ and $V_B(t)=\alpha_t(B^c)$ simultaneously. Moreover,
\begin{equation}\label{eq:decomp}
 V_A(t)=V_B(t)+bV_{A\mid B}((t\wedge b)/b),
\end{equation}
where $V_{A\mid B}$ is the partial transport value associated with $A$ under $P_B$.
\end{proposition}
\begin{proof}
For $P(C)>0$, write $\widehat P_C=P|_C/P(C)$. Define
\begin{align*}
 \alpha_t={}(t\wedge a)\widehat P_A
 +((t\wedge b)-a)_+\widehat P_{B\setminus A}
 +(t-b)_+\widehat P_{B^c},
\end{align*}
omitting terms for zero-probability regions. The three coefficients are nonnegative, sum to $t$ and are bounded by the probabilities of their respective disjoint regions. Thus $\alpha_t$ is feasible. Each coefficient is nondecreasing in $t$, giving $\alpha_s\leq\alpha_t$ for $s\leq t$. By construction, $\alpha_t(A)=t\wedge a$ and $\alpha_t(B)=t\wedge b$, attaining both upper bounds on these quantities for any feasible submeasure. This proves simultaneous optimality. Since $A^c$ is the disjoint union of $B^c$ and $B\setminus A$,
\(
 V_A(t)=V_B(t)+((t\wedge b)-a)_+.
\)
By Proposition~\ref{prop:partial} under $P_B$, $V_{A\mid B}(s)=(s-a/b)_+$, which gives \eqref{eq:decomp}.
\end{proof}

\begin{figure}[t]
\centering
\begin{tikzpicture}[x=4.65cm,y=1.8cm,>=stealth,
                    font=\footnotesize]
\draw[->] (0,0)--(1.06,0) node[below] {$t$};
\draw[->] (0,0)--(0,.89) node[left] {$V$};
\def\a{.28}\def\b{.62}
\draw[densely dotted] (\a,0)--(\a,.76);
\draw[densely dotted] (\b,0)--(\b,.76);
\draw[very thick] (0,0)--(\a,0)--(1,.72)
 node[right] {$V_A$};
\draw[thick,dashed] (0,0)--(\b,0)--(1,.38)
 node[right] {$V_B$};
\draw[thick,dash dot] (0,0)--(\a,0)--(\b,.34)--(1,.34);

\foreach \x/\l in {0/0,\a/a,\b/b,1/1}
 {\draw (\x,0)--(\x,-.035) node[below] {$\l$};}
\draw[<->] (\a,-.29)--(\b,-.29)
 node[midway,below] {$(a,b]$};
\draw[<->] (\b,-.29)--(1,-.29)
 node[midway,below] {$(b,1]$};
\end{tikzpicture}
\caption{Partial transport values associated with two nested
events. The solid and dashed curves represent $V_A$ and $V_B$,
respectively, and the dash-dotted curve represents their
difference $((t\wedge b)-a)_+$. The intervals $(b,1]$ and
$(a,b]$ identify where $V_B$ and $V_A-V_B$, respectively,
have positive marginal transportation costs.}
\label{fig:matching}
\end{figure}
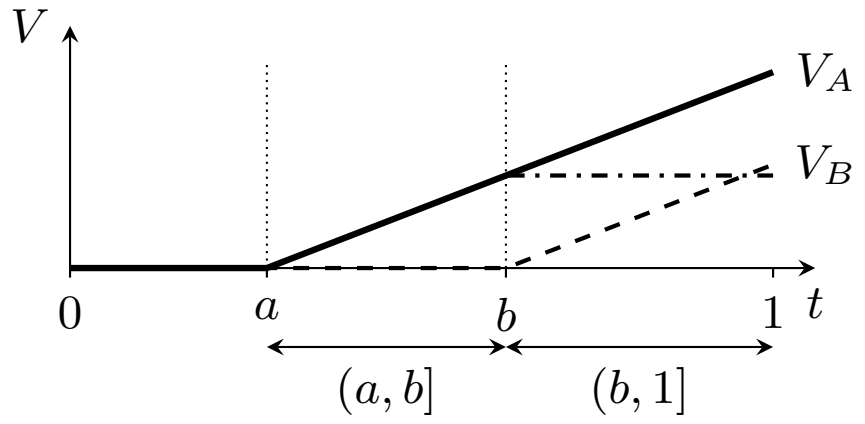

Since $V_B'(t)=\ind\{t>b\}$ and $V_A'(t)-V_B'(t)=\ind\{a<t\leq b\}$ almost everywhere, the costly intervals satisfy
\begin{equation}\label{eq:interval}
 (a,1]=(b,1]\cup(a,b],\quad (a,b]=b(a/b,1].
\end{equation}
The first identity decomposes the interval associated
with observing $A$ into intervals for two successive
observations, so their lengths should be additive.
The second represents the interval associated with
the additional observation on two probability mass
scales. Because changing scales does not change what
is observed, its measured length should remain
invariant (Figure~\ref{fig:matching}).

\subsection{Finite chains of nested matches}\label{sec:nestedchain}

Successive observations need not be restricted to two stages. If the events compatible with the observations form a nested chain, the ordering of the costs used in Proposition~\ref{prop:nested} extends to the entire chain. Does there exist a single family of source submeasures that is optimal at every stage, even when the relative importance attached to the stages varies?

\begin{proposition}[Simultaneous optimality along nested chains]\label{prop:nestedchain}
Let $A_1\subseteq\cdots\subseteq A_m$ be a finite chain of events and write $a_j=P(A_j)$. There exists a family $\alpha_t$, $t\in[0,1]$, with $0\leq\alpha_t\leq P$, $\alpha_t(\Omega)=t$ and $\alpha_s\leq\alpha_t$ for $s\leq t$, such that
\begin{equation}\label{eq:chain-opt}
 V_{A_j}(t)=\alpha_t(A_j^c),\qquad j=1,\ldots,m.
\end{equation}
Consequently, for every collection of nonnegative weights $w_1,\ldots,w_m$,
\begin{equation}\label{eq:chain-weight}
 \min_{\substack{0\leq\alpha\leq P\\\alpha(\Omega)=t}}
 \sum_{j=1}^m w_j\alpha(A_j^c)
 =\sum_{j=1}^m w_j V_{A_j}(t).
\end{equation}
The same $\alpha_t$ attains the minimum for every such collection of weights.
\end{proposition}
\begin{proof}
Set $A_0=\varnothing$, $A_{m+1}=\Omega$, $a_0=0$ and $a_{m+1}=1$. For $j=1,\ldots,m+1$, put $C_j=A_j\setminus A_{j-1}$. Extending the construction in Proposition~\ref{prop:nested}, define
\begin{equation}\label{eq:chain-alpha}
 \alpha_t=\sum_{j=1}^{m+1}((t\wedge a_j)-a_{j-1})_+\widehat P_{C_j},
 \qquad \widehat P_{C_j}=P|_{C_j}/P(C_j),
\end{equation}
where terms with $P(C_j)=0$ are omitted. Each coefficient is nonnegative, bounded by $a_j-a_{j-1}$, and nondecreasing in $t$. Since the regions are disjoint, $\alpha_t\leq P$ and $\alpha_s\leq\alpha_t$ for $s\leq t$. The coefficient can also be written $(t\wedge a_j)-(t\wedge a_{j-1})$, so summation gives $\alpha_t(\Omega)=t$ and $\alpha_t(A_j)=t\wedge a_j$. Hence $\alpha_t(A_j^c)=(t-a_j)_+=V_{A_j}(t)$ by Proposition~\ref{prop:partial}. For any other feasible $\alpha$, each $\alpha(A_j^c)\geq V_{A_j}(t)$. Multiplying by $w_j\geq0$ and summing gives the lower bound in \eqref{eq:chain-weight}, attained by $\alpha_t$.
\end{proof}

The result means that an increase in the prescribed mass can be accommodated without reallocating mass already selected. Moreover, no compromise across the individual matching objectives is required. To see the dual implication, let $c(\omega,z)=\sum_j w_j\ind_{A_j^c}(\omega)$ and denote the value in \eqref{eq:chain-weight} by $V_w(t)$. On the successive regions $C_j$, the cost is $\sum_{i<j}w_i$. The usual mass-constraint dual is
\begin{equation}\label{eq:chain-dual}
 V_w(t)=\sup_{\eta\in\R}\left\{\eta t-\int(\eta-c(\omega,z))_+\,dP(\omega)\right\}.
\end{equation}
Indeed, pointwise minimization of the Lagrangian over $0\leq d\alpha/dP\leq1$ gives the displayed objective, and finite-dimensional linear programming duality gives equality. By \eqref{eq:chain-weight}, away from the matching thresholds,
\begin{equation}\label{eq:chain-shadow}
 V_w'(t)=\sum_{j=1}^m w_j\ind\{t>a_j\}.
\end{equation}
For an interior mass level between consecutive distinct thresholds, this derivative is the cost of the region from which the next unit of mass is drawn and is an optimal multiplier in \eqref{eq:chain-dual}. At a threshold in $(0,1)$ the interval between the left and right derivatives consists of optimal multipliers. The individual costly intervals therefore remain identifiable within a weighted matching problem.

If $a_1>0$, iterating \eqref{eq:compose} also gives $M_{A_1}=\prod_{j=1}^m M_{A_j\mid A_{j+1}}$, where $A_{m+1}=\Omega$. The costly interval $(a_1,1]$ is the disjoint union of $(a_j,a_{j+1}]$, $j=1,\ldots,m$, and $(a_j,a_{j+1}]=a_{j+1}(a_j/a_{j+1},1]$. Thus the two geometric properties identified for two successive observations persist for an entire finite sequence.

\section{Requirements for geometric measurement}\label{sec:geometry}
\subsection{Ground geometry}

The partial transport problems identify intervals of costly mass levels but do not prescribe how their lengths should be measured. Unlike Euclidean length, a measure reflecting relative reductions should respect both identities in \eqref{eq:interval}.

Let $\mathcal T=(0,1]$ be the space of positive probability mass levels. I impose the following requirements on a metric $d$ on $\mathcal T$.
\noindent\textit{(G1) Threshold additivity:} $d(a,c)=d(a,b)+d(b,c)$ for $0<a\leq b\leq c\leq1$.

\noindent\textit{(G2) Mass-scale neutrality:} For $a,b,s\in\mathcal T$, $d(sa,sb)=d(a,b)$.

The first permits insertion of intermediate thresholds. The second gives $d(a,b)=d(a/b,1)$ for $a\leq b$: the measured reduction is unchanged in the conditional mass scale. This is a measurement requirement, not homogeneity of the partial transport value itself. Do these two requirements determine the ground geometry? The following result shows that they do, up to the choice of measurement units.

\begin{theorem}\label{thm:ground}
A metric $d$ satisfies (G1) and (G2) if and only if, for some $\kappa>0$,
\begin{equation}\label{eq:logmetric}
 d(a,b)=\kappa|\log a-\log b|.
\end{equation}
\end{theorem}
\begin{proof}
Define $g(a)=d(a,1)$. By (G1), for $a\leq b$,
\begin{equation}\label{eq:ground-g}
 d(a,b)=g(a)-g(b).
\end{equation}
Since $d(a,b)>0$ for $a\ne b$, $g$ is strictly decreasing, with $g(1)=0$. By symmetry, $d(a,b)=|g(a)-g(b)|$ for all $a,b\in\mathcal T$. Applying (G2) gives $d(ab,b)=d(a,1)=g(a)$, whereas \eqref{eq:ground-g} gives $d(ab,b)=g(ab)-g(b)$. Hence
\begin{equation}\label{eq:ground-functional}
 g(ab)=g(a)+g(b),\qquad a,b\in\mathcal T.
\end{equation}
Define $h(u)=g(e^{-u})$ for $u\geq0$. Then $h$ is strictly increasing and $h(u+v)=h(u)+h(v)$ by \eqref{eq:ground-functional}. Put $\kappa=h(1)>0$. Additivity gives $h(m)=m\kappa$, $h(1/n)=\kappa/n$ and $h(m/n)=m\kappa/n$ for nonnegative integers $m$ and positive integers $n$. For any $u\geq0$, choose nonnegative rationals $r_n\leq u\leq s_n$ tending to $u$. Since $h$ is increasing,
\[
 \kappa r_n=h(r_n)\leq h(u)\leq h(s_n)=\kappa s_n.
\]
Letting $n\to\infty$ yields $h(u)=\kappa u$. Thus additivity and monotonicity suffice, without a separate continuity requirement. Consequently $g(a)=-\kappa\log a$, proving \eqref{eq:logmetric}.

Conversely, \eqref{eq:logmetric} defines a metric via the injective coordinate $a\mapsto\kappa\log a$. For $a\leq b\leq c$, the logarithmic differences telescope, giving (G1), and $\log(sa)-\log(sb)=\log a-\log b$ gives (G2).
\end{proof}

The logarithmic functional equation is classical; here it arises from requirements on distances, not on entropy. The normalization $\kappa=1$ gives nats, and $\kappa=1/\log2$ gives bits. For $\kappa=1$, $d(a,b)=\int_a^b dt/t$ when $a\leq b$. On $(0,\infty)$, $dt/t$ is Haar measure for multiplication (the pullback of Lebesgue measure by $\log$), unique up to scale. Its restriction to the multiplicative semigroup $\mathcal T$ measures reductions in matchable mass. Proposition~\ref{prop:partial} gives, for $a=P(A)>0$,
\begin{equation}\label{eq:shadow}
 d(a,1)=-\log a=\int_0^1 V_A'(t)\frac{dt}{t}.
\end{equation}
Information associated with observing $A$ is thus the integrated optimal shadow price. The unique scale-neutral extension to positive real numbers will be used for relative entropy: any two positive mass levels can be rescaled by a common factor into $(0,1]$.

\paragraph{The multiplicative group and its Haar measure.}
Why does the invariant length measure extend naturally beyond probability mass levels? The functional equation \eqref{eq:ground-functional} gives the algebraic structure behind this extension. The space $\mathcal T=(0,1]$ is a commutative semigroup with identity one under multiplication. Successive matching proportions compose by this operation, as in \eqref{eq:compose}. The map $g(a)=-\kappa\log a$ is a continuous semigroup isomorphism from $(\mathcal T,\times)$ onto $([0,\infty),+)$. In particular, the conversion of successive proportional reductions into additive lengths is a consequence of the algebra of matching and the measurement requirements. The semigroup is not a group because the inverse of a mass level below one exceeds one. Its extension to $G=((0,\infty),\times)$ is a locally compact abelian group in the usual topology, with $\log:G\to(\mathbb R,+)$ a topological group isomorphism. The extended logarithmic metric induces this same topology.

A Haar measure on $G$ is a nonzero Radon measure invariant under multiplication by any $s>0$ (see, e.g., \citealp{folland2016}). The pullback of Lebesgue measure under the logarithm is such a measure: for Borel $E\subseteq G$, let
\begin{equation}\label{eq:haar}
 \mu(E)=\int_E\frac{dt}{t}.
\end{equation}
Indeed, by the substitution $t=su$, $\mu(sE)=\int_E du/u=\mu(E)$. The measure is locally finite and regular because it is the pullback by a homeomorphism of Lebesgue measure. By uniqueness of Haar measure, every Haar measure on $G$ is a positive multiple of $\mu$. The ground-metric length measure is therefore $\kappa\mu$ restricted to $\mathcal T$, and $\mu((a,b])=\log(b/a)$ under the normalization in nats.

This interpretation clarifies the role of the two ground-metric requirements. Threshold additivity corresponds to adding the measures of adjacent intervals, while mass-scale neutrality corresponds to their invariance under the group operation. The dual problem in Proposition~\ref{prop:partial} identifies the optimal marginal cost of transporting additional mass, namely $V_A'(t)$ almost everywhere. Thus \eqref{eq:shadow} is an integral of the optimal shadow price against the restriction of Haar measure to the probability mass scale. Haar invariance explains why the integrated marginal cost associated with a further observation is unchanged when the reduction is expressed in a conditional mass scale. For example, for $A\subseteq B$ with $0<a\leq b$,
\[
 \int_0^1 [V_A'(t)-V_B'(t)]\,\mu(dt)
 =\mu((a,b])=\mu((a/b,1])
 =\int_0^1 V_{A\mid B}'(t)\,\mu(dt).
\]
The full group $G$, rather than only $\mathcal T$, will subsequently allow scaled comparisons of probability measures at arbitrary positive relative mass scales.

\paragraph{Integration along nested chains.}
The length measure also allows the weighted partial-matching problem to be interpreted geometrically. For the nested chain in Proposition~\ref{prop:nestedchain}, suppose all $a_j>0$ and use the normalization $\kappa=1$. Integrating \eqref{eq:chain-shadow} against the characterized length measure gives
\[
 \int_0^1 V_w'(t)\frac{dt}{t}=\sum_{j=1}^m w_j d(a_j,1).
\]
In addition, threshold additivity and mass-scale neutrality yield
\[
 d(a_1,1)=\sum_{j=1}^m d(a_j,a_{j+1})
 =\sum_{j=1}^m d(a_j/a_{j+1},1).
\]
These identities describe two different aspects of a chain: aggregation of shadow prices across matching objectives, and additivity of the information associated with successive reductions in matchable mass. Both hold before the aggregation of information across random realizations is considered.

\subsection{Distributional aggregation}\label{sec:aggregation}

Before an experiment is observed, the matching threshold is random. Taking the expectation of its ground distance from certainty would prescribe arithmetic aggregation. I instead investigate whether aggregation follows from requirements on the distributional geometry.

Let $\Pfin(\mathcal T)$ denote the finitely supported probability measures on $\mathcal T$. To distinguish threshold additivity from mass-scale neutrality, consider any ground metric $d$ satisfying (G1). I impose two requirements on a metric $\mathcal D$ on $\Pfin(\mathcal T)$:

\noindent\textit{(D1) Ground-metric consistency:} $\mathcal D(\delta_a,\delta_b)=d(a,b)$.

\noindent\textit{(D2) Mixture subadditivity:} for finite families $R_i,S_i$ and probability weights $w_i$,
\begin{equation}\label{eq:mix}
 \mathcal D\Big(\sum_iw_iR_i,\sum_iw_iS_i\Big)
 \leq\sum_iw_i\mathcal D(R_i,S_i).
\end{equation}
Requirement (D1) ensures consistency for deterministic thresholds. Requirement (D2) allows pooling to reduce discrepancies: the pairs $(\delta_a,\delta_b)$ and $(\delta_b,\delta_a)$ have identical equally weighted mixtures despite positive within-group distances when $a\ne b$. Equality is thus not imposed, unlike convex linearity for information loss under weighted disjoint unions in \citet{baez2011}.

I refer to metrics satisfying (D1) and (D2) as compatible
metrics, in analogy with the compatible norms studied by
\citet{melleray2008}. One example is Wasserstein-1,
\begin{equation}\label{eq:wass}
 \W(R,S)=\min_{\pi\in\Pi(R,S)}\int d(a,b)\,d\pi(a,b),
\end{equation}
where $\Pi(R,S)$ is the set of couplings of $R,S$ on $\mathcal T^2$. Point-mass couplings establish (D1), and mixtures of optimal couplings establish (D2). The requirements do not uniquely determine the extension. When is its choice immaterial?

The nested matches associated with successive observations
suggest that stochastic ordering of the matching-threshold
distributions may be relevant to this question.
Write $R\preceq_{\rm st} S$ if $F_R(t)\geq F_S(t)$ for
every $t$, where $F_R(t)=R((0,t])$ is the CDF. By
Strassen's theorem \citep{strassen1965}, this is equivalent
to the existence of a coupling $(U,V)$ with respective
laws $R,S$ such that $U\leq V$ almost surely. The pair
is stochastically comparable if either order holds.

The treatment of relative entropy also requires laws on
$(0,\infty)$ that need not have finite support.
Let $\mathcal P_1^d$ denote probability measures with
finite absolute logarithmic first moment.
Under the normalized logarithmic metric, impose (D1),
(D2), and lower semicontinuity of $\mathcal D$ under
joint $\W$-convergence. This additional condition
extends the finite-support argument; Shannon entropy
does not require it.

The following result establishes sharp bounds on
compatible metrics and characterizes when they agree.

\begin{theorem}[Agreement of compatible metrics]\label{thm:aggregation}
For a threshold-additive ground metric on $\mathcal T$, put $g(t)=d(t,1)$. For every metric $\mathcal D$ satisfying (D1) and (D2) and every $R,S\in\Pfin(\mathcal T)$,
\begin{equation}\label{eq:metric-envelope}
 \left|\int g\,d(R-S)\right|\leq\mathcal D(R,S)\leq\W(R,S).
\end{equation}
The bounds are the infimum and maximum over compatible metrics. All compatible metrics agree at $(R,S)$ if and only if $R$ and $S$ are stochastically comparable. In particular,
\begin{equation}\label{eq:dirac}
 \mathcal D(R,\delta_1)=\int_{\mathcal T}d(t,1)\,dR(t).
\end{equation}
Moreover, for $d(a,b)=|\log a-\log b|$ and $g(t)=-\log t$, the bounds and agreement characterization extend to $\mathcal P_1^d$ when the metrics are required to be lower semicontinuous in $\W$.
\end{theorem}
\begin{proof}
First consider finitely supported measures. Fix a coupling $\pi\in\Pi(R,S)$ and write $\pi_{ab}=\pi(\{(a,b)\})$. Its marginals have the representations
\(
 R=\sum_{a,b}\pi_{ab}\delta_a,\; S=\sum_{a,b}\pi_{ab}\delta_b,
\)
where the sums range over the Cartesian product of their supports. Thus both distributions are mixtures of point masses with common probability weights. Applying (D2) and (D1) gives
\begin{align*}
 \mathcal D(R,S)\leq\sum_{a,b}\pi_{ab}\mathcal D(\delta_a,\delta_b)=\int d(a,b)\,d\pi(a,b).
\end{align*}
Minimizing over $\Pi(R,S)$ gives the upper bound, attained by $\W$ itself.

Next, choose endpoints $0<\ell\leq u$ enclosing both supports, with $u=1$ on $\mathcal T$. The argument also applies to arbitrary positive finite supports for the logarithmic metric. By (D1), the triangle inequality and the upper bound,
\begin{align*}
 d(\ell,u)&\leq\mathcal D(\delta_\ell,R)+\mathcal D(R,\delta_u)\\
 &\leq\W(\delta_\ell,R)+\W(R,\delta_u)\\
 &=\int[d(\ell,t)+d(t,u)]\,dR(t)\\
 &=d(\ell,u),
\end{align*}
where the first equality uses the unique coupling when one marginal is a point mass, and the last follows from threshold additivity. Both individual upper bounds must be attained: otherwise their sum would be strictly smaller than $d(\ell,u)$, contradicting the triangle inequality. In particular, $\mathcal D(R,\delta_u)=\int d(t,u)\,dR(t)$, proving \eqref{eq:dirac} when $u=1$. The reverse triangle inequality gives
\begin{align*}
 \mathcal D(R,S)&\geq|\mathcal D(R,\delta_u)-\mathcal D(S,\delta_u)|\\
&=\left|\int g\,d(R-S)\right|,
\end{align*}
because $d(t,u)=g(t)-g(u)$ for $t\leq u$ in both settings.

For general $R,S\in\mathcal P_1^d$, truncate their logarithmic coordinates to $[-n,n]$ and round to a grid of mesh $1/n$. The expected absolute approximation errors tend to zero by integrability. Exponentiating yields finitely supported laws $R_n,S_n$ converging to $R,S$ in $\W$. Lower semicontinuity extends the upper bound. Now
\begin{align*}
 &|\mathcal D(R_n,S_n)-\mathcal D(R,S)|\\
 &\quad\leq\mathcal D(R_n,R)+\mathcal D(S_n,S)\\
 &\quad\leq\W(R_n,R)+\W(S_n,S)\to0.
\end{align*}
The logarithmic means converge by the Lipschitz property of $\log$, extending the lower bound.

To establish sharpness of the lower bound, for $0<\epsilon\leq1$ define
\begin{equation}\label{eq:metric-family}
 \mathcal D_\epsilon(R,S)=\max\left\{\left|\int g\,d(R-S)\right|,\epsilon\W(R,S)\right\}.
\end{equation}
The first term is a pseudometric by linearity of integration and the scalar triangle inequality: it may vanish for distinct distributions with the same $g$-mean. The second term is a metric, so their maximum is a metric. By threshold additivity, $|g(a)-g(b)|=d(a,b)$, giving (D1). Both terms are jointly convex in $(R,S)$, the first by convexity of absolute value and the second by (D2) for Wasserstein-1. Their maximum is jointly convex and satisfies (D2). In the logarithmic case both terms are continuous in $\W$, since $g$ is 1-Lipschitz. Letting $\epsilon\downarrow0$ proves the lower bound is the infimum.

For finite supports let $t_1<\cdots<t_K$ be their ordered union. Write $C_k=F_R(t_k)-F_S(t_k)$ and $d_k=d(t_k,t_{k+1})$ for $k<K$. Here $C_k$ measures the net difference in mass at or below $t_k$, and $d_k>0$ is the distance between adjacent thresholds. Since $R-S$ has zero total mass, summation by parts and threshold additivity give
\[
 \begin{aligned}
 \int g\,d(R-S)&=\sum_{k<K}[g(t_k)-g(t_{k+1})]C_k=\sum_{k<K}d_k C_k.
 \end{aligned}
\]
In the coordinate $g$, the Wasserstein formula of \citet{vallender1974} gives $\W(R,S)=\sum_{k<K}d_k|C_k|$. The two bounds coincide exactly when all nonzero $C_k$ have the same sign, that is, when the pair is stochastically comparable. (If $K=1$, the measures coincide.) Otherwise some $\mathcal D_\epsilon$ is strictly smaller than $\W$.

For general logarithmic first moments the same formula in logarithmic coordinates becomes
\begin{equation}\label{eq:cdf}
 \W(R,S)=\int_0^\infty|F_R(t)-F_S(t)|\frac{dt}{t}.
\end{equation}
The tail-integral identity for integrable real random variables gives
\(
 \int g\,d(R-S)=\int_0^\infty[F_R(t)-F_S(t)]\frac{dt}{t}.
\) Equality of the bounds holds exactly when the CDF difference has constant sign almost everywhere, equivalently everywhere by right continuity. The sharpness argument again proves the characterization of universal agreement.
\end{proof}

In view of \eqref{eq:haar}, the distance in \eqref{eq:cdf} is the $L^1(\mu)$ norm of the CDF difference. Although Haar measure has infinite total mass, the difference is integrable under the logarithmic first-moment condition. In particular, scaling both distributions by a common positive factor leaves this distance unchanged.

The proof explains arithmetic aggregation: threshold
additivity and the triangle inequality force the
expected-distance upper bounds to be attained.
The upper bound in \eqref{eq:metric-envelope} extends
Kantorovich--Rubinstein maximality
\citep[Theorem~1]{melleray2008} beyond norm-induced metrics.
In the finite ordinal setting, norm inducibility, local
ground-metric consistency, and threshold separability
characterize the norm \citep{tabri2026ordinal}; here,
agreement is characterized without imposing threshold
separability. This characterization explains when the
choice of metric is immaterial for measuring information
and why Wasserstein distance can distinguish experiments
that entropy cannot.

In the finite-support argument, the signed difference $R-S$ decomposes as $\sum_{k<K}C_k(\delta_{t_k}-\delta_{t_{k+1}})$. The norm characterized by norm inducibility, local ground-metric consistency and threshold separability in \citet[Theorem~2.1]{tabri2026ordinal} adds the absolute costs $d_k|C_k|$ of these elementary directions for every signed difference. Here the same absolute sum is forced without imposing separability only when the $C_k$ have a common sign. Thus it is the particular comparison, rather than a global choice of aggregation principle, that makes the upper bound bind for every compatible metric.

\subsection{Metric additivity along ordered chains}\label{sec:orderedchains}

The agreement characterization concerns a pair of distributions. Successive observations, however, give rise to sequences of distributions. If these are stochastically ordered, do their successive distances add to the endpoint distance, and can one coupling and one dual potential certify all these comparisons? The following result establishes both properties. In the remainder of this subsection use the normalized logarithmic metric on $(0,\infty)$; the same argument on $\mathcal T$ applies to finitely supported distributions and any threshold-additive ground metric by replacing $-\log t$ with $d(t,1)$.

\begin{theorem}[Ordered chains and common optimality]\label{thm:orderedchain}
Let $R_0\preceq_{\rm st}R_1\preceq_{\rm st}\cdots\preceq_{\rm st}R_m$ in $\mathcal P_1^d$. For each $0\leq i<j\leq m$ and every compatible metric $\mathcal D$ satisfying the conditions of Theorem~\ref{thm:aggregation},
\begin{align}
 \mathcal D(R_i,R_j)&=\W(R_i,R_j)
 =\int \log t\,d(R_j-R_i)(t)\notag\\
 &=\sum_{k=i+1}^j\W(R_{k-1},R_k).\label{eq:orderedchain}
\end{align}
There exists a joint coupling of all the $R_i$ whose two-dimensional marginals are optimal for every pair. The function $f(t)=-\log t$ is a common optimal Kantorovich--Rubinstein potential for every pair oriented from $R_i$ to $R_j$, $i<j$ (and $-f$ for the reverse orientation).
\end{theorem}
\begin{proof}
Let $U$ be uniform on $(0,1)$ and set $T_i=F_{R_i}^{-1}(U)$, using generalized quantiles. Stochastic ordering gives $T_0\leq\cdots\leq T_m$ almost surely. All the logarithmic moments are finite. For $i<j$, the function $f=-\log$ is 1-Lipschitz relative to $d$. The dual lower bound and the cost of the coupling give
\[
 \int f\,d(R_i-R_j)\leq\W(R_i,R_j)
 \leq\E[d(T_i,T_j)]=\int f\,d(R_i-R_j).
\]
Thus the common coupling and potential are optimal. Telescoping the integral yields the final equality in \eqref{eq:orderedchain}; the first equality is Theorem~\ref{thm:aggregation}. For any coupling of an ordered pair, equality in the dual bound requires $d(T_i,T_j)=f(T_i)-f(T_j)$ almost surely, which holds precisely when $T_i\leq T_j$. This also characterizes all optimal couplings of each ordered pair.
\end{proof}

The length of an ordered finite chain is therefore determined by its endpoints, regardless of the number of intermediate stages. This is a statement about the sum of the successive distances; it does not require that the chain be embedded in a continuous path of statistically realizable distributions. In contrast, for an arbitrary finite sequence, the CDF representation \eqref{eq:cdf} implies
\[
 \sum_{k=1}^m\W(R_{k-1},R_k)-\W(R_0,R_m)
 =\int_0^\infty\left[\sum_{k=1}^m|\Delta_k(t)|-
 \left|\sum_{k=1}^m\Delta_k(t)\right|\right]\frac{dt}{t},
\]
where $\Delta_k=F_{R_k}-F_{R_{k-1}}$. The integrand is nonnegative and vanishes exactly when, at that mass level, the nonzero increments have a common sign. Thus equality of path length and endpoint distance is equivalent to this sign condition almost everywhere. An ordered chain satisfies it, but additivity alone does not imply stochastic ordering in a common direction across all mass levels.

\section{Entropy as a transport distance}\label{sec:entropy}

The preceding section characterizes distances on distributions of mass levels without imposing an information functional. To measure uncertainty about an experiment before observing its outcome, I now construct such a distribution from the partial matches associated with its possible outcomes. The ordered-chain result will also explain how the distance changes under successive observations.
\subsection{The distribution of maximal matching thresholds}\label{sec:thresholds}

For a finite random variable $X$ with probabilities $p_x=P(X=x)$, Proposition~\ref{prop:partial} gives $M_{A_x}=p_x$ for $A_x=\{X=x\}$. Before observing $X$, the threshold $p_X(\omega)=p_{X(\omega)}$ is random, with \emph{matching-threshold distribution}
\begin{equation}\label{eq:threshold}
 \M_X=\law(p_X)=\sum_{x:p_x>0}p_x\delta_{p_x}.
\end{equation}
Each outcome contributes its probability to the mass at its threshold. A deterministic experiment has $\M_X=\delta_1$, the benchmark for certainty.

Under $\kappa=1$, the information spectrum \citep{shkel2023} is the CDF of the random ground distance $d(p_X,1)=-\log p_X$. The law $\M_X$, however, is constructed before choosing a metric. Rather than prescribing an aggregation of ground distances, define $\mathcal H(X)=\mathcal D(\M_X,\delta_1)$ for a compatible metric $\mathcal D$. The following result shows that this distance is independent of the compatible extension and yields Shannon entropy up to the choice of units.

\begin{theorem}[Geometric characterization of Shannon entropy]\label{thm:entropy}
Let $d$ be a metric on $\mathcal T$ satisfying (G1) and (G2), and let $\mathcal D$ be a metric on $\Pfin(\mathcal T)$ satisfying (D1) and (D2) with respect to $d$. Then, for every finite random variable $X$,
\begin{equation}\label{eq:entropyW}
 \mathcal H(X)=\mathcal D(\M_X,\delta_1)=\W(\M_X,\delta_1)=\kappa H(X),
\end{equation}
where $H(X)=-\sum_{x:p_x>0}p_x\log p_x$ and $\kappa>0$ is the constant in \eqref{eq:logmetric}.
\end{theorem}
\begin{proof}
By Theorem~\ref{thm:ground}, $d(a,b)=\kappa|\log a-\log b|$. By Theorem~\ref{thm:aggregation}, all compatible metrics agree on $(\M_X,\delta_1)$, and \eqref{eq:dirac} gives
\begin{align*}
 \mathcal H(X)&=\W(\M_X,\delta_1)=\int_{\mathcal T}d(t,1)\,d\M_X(t)\\
 &=\sum_{x:p_x>0}p_xd(p_x,1)=-\kappa\sum_{x:p_x>0}p_x\log p_x.
\end{align*}
\end{proof}

Requirements (G1) and (G2) determine logarithmic measurement; (D1), (D2), threshold additivity and the triangle inequality force arithmetic aggregation.

Adopt $\kappa=1$ from now on. As $V_{A_x}'(t)=\ind\{t>p_x\}$ almost everywhere, $\sum_xp_xV_{A_x}'(t)=F_{\M_X}(t)$ except at matching thresholds. Averaging \eqref{eq:shadow} over realizations gives
\begin{equation}\label{eq:entropyV}
 H(X)=\int_0^1 F_{\M_X}(t)\frac{dt}{t}
 =\E\left[\int_0^1 V_{A_X}'(t)\frac{dt}{t}\right],
\end{equation}
where $A_X$ is the event corresponding to the realized value of $X$. Entropy is both the expected integrated shadow price and the optimal transportation cost to certainty.

\subsection{Refinement, conditional entropy and duality}\label{sec:refinement}

How does the distance from the benchmark for certainty change with an additional observation? For jointly distributed finite $X,Y$, let $p_{xy}=P(X=x,Y=y)$ and $p_{y\mid x}=P(Y=y\mid X=x)$ for $p_x>0$. Refining $X$ to $(X,Y)$ yields the nested matches of Section~2.2, with realized thresholds
\begin{equation}\label{eq:ordered}
 p_{XY}=p_Xp_{Y\mid X}\leq p_X\leq1\quad P\text{-a.s.}
\end{equation}
Here $p_{Y\mid X}$ is evaluated at the realized pair, and $\M_{XY}\preceq_{\rm st}\M_X\preceq_{\rm st}\delta_1$.

The additional uncertainty can be measured by averaging uncertainties in conditional mass scales, giving $H(Y\mid X)=\sum_{x:p_x>0}p_xH(Y\mid X=x)$, or by the distance between $\M_{XY}$ and $\M_X$ in the original scale. The following result establishes their agreement and identifies the grouping property with metric additivity.

\begin{theorem}[Geometry of the grouping property]\label{thm:group}
Suppose $d$ and $\mathcal D$ satisfy the four measurement requirements (G1), (G2), (D1) and (D2), and normalize $d$ so that $\kappa=1$. Then
\begin{align}
 H(Y\mid X)&=\mathcal D(\M_{XY},\M_X)\notag\\
 &=\W(\M_{XY},\M_X),\label{eq:condW}\\
 \W(\M_{XY},\delta_1)&=\W(\M_{XY},\M_X)\notag\\
 &\quad+\W(\M_X,\delta_1).\label{eq:triangle}
\end{align}
Moreover, the coupling induced by $(p_{XY},p_X)$ is optimal for the transport problem in \eqref{eq:condW}. A single function $f(t)=-\log t$ attains the Kantorovich--Rubinstein dual optimum for all three Wasserstein distances in \eqref{eq:triangle}, oriented from the stochastically smaller to the larger distribution.
\end{theorem}
\begin{proof}
First consider $R,S\in\Pfin(\mathcal T)$ with $R\preceq_{\rm st}S$, and let $(U,V)$ be an ordered coupling, so $U\leq V$ almost surely with laws $R,S$. By Theorem~\ref{thm:ground}, $f(t)=-\log t$ is 1-Lipschitz with respect to $d$, because $|f(a)-f(b)|=d(a,b)$. Thus it is feasible for the Kantorovich--Rubinstein dual problem
\[
 \W(R,S)=\sup_{\varphi:\operatorname{Lip}_d(\varphi)\leq1}\int_{\mathcal T}\varphi\,d(R-S),
\]
where $\operatorname{Lip}_d(\varphi)\leq1$ means $|\varphi(a)-\varphi(b)|\leq d(a,b)$ for all $a,b\in\mathcal T$. Since $f$ is decreasing and $U\leq V$, the cost of the ordered coupling satisfies
\begin{align*}
 \int f\,d(R-S)&\leq\W(R,S)\leq\E[d(U,V)]\\
 &=\E[f(U)-f(V)]=\int f\,d(R-S).
\end{align*}
Hence the coupling and $f$ are primal and dual optimal, respectively.

By \eqref{eq:ordered}, the coupling induced by $(p_{XY},p_X)$ is ordered and hence optimal. For each $(x,y)$ with $p_{xy}>0$, mass-scale neutrality (G2) gives
\[
 d(p_{xy},p_x)=d(p_xp_{y\mid x},p_x)=d(p_{y\mid x},1).
\]
The ground distance associated with the additional observation is therefore unchanged by expressing it in the conditional probability mass scale. Consequently,
\begin{align*}
 \W(\M_{XY},\M_X)&=\E[d(p_{XY},p_X)]\\
 &=\sum_{x,y:p_{xy}>0}p_{xy}d(p_{xy},p_x)\\
 &=\sum_{x:p_x>0}p_x
 \sum_{y:p_{y\mid x}>0}p_{y\mid x}d(p_{y\mid x},1)\\
 &=\sum_{x:p_x>0}p_xH(Y\mid X=x)\\
 &=H(Y\mid X),
\end{align*}
where the penultimate equality uses Theorem~\ref{thm:entropy} for the conditional experiment. Since $\M_{XY}\preceq_{\rm st}\M_X$, Theorem~\ref{thm:aggregation} gives
\(
 \mathcal D(\M_{XY},\M_X)=\W(\M_{XY},\M_X),
\)
which establishes \eqref{eq:condW}.

Finally, $f$ is dual optimal for each ordered pair in $\M_{XY}\preceq_{\rm st}\M_X\preceq_{\rm st}\delta_1$. Therefore
\begin{align*}
 \W(\M_{XY},\delta_1)&=\int f\,d(\M_{XY}-\delta_1)\\
 &=\int f\,d(\M_{XY}-\M_X)+\int f\,d(\M_X-\delta_1)\\
 &=\W(\M_{XY},\M_X)+\W(\M_X,\delta_1),
\end{align*}
which establishes \eqref{eq:triangle} without invoking the entropy decomposition property.
\end{proof}

\begin{figure}[t]
\centering
\begin{tikzpicture}[x=1cm,y=1cm,>=stealth,
                    font=\footnotesize]
\draw[very thick] (0,0)--(2.2,0)--(5.0,0);
\draw[<->] (0,.26)--(2.2,.26)
 node[midway,above] {$H(X)$};
\draw[<->] (2.2,.26)--(5,.26)
 node[midway,above] {$H(Y\mid X)$};
\draw[<->] (0,1.03)--(5,1.03)
 node[midway,above] {$H(X,Y)$};
\foreach \x/\lab in
 {0/{\delta_1},2.2/{\M_X},5/{\M_{XY}}}
 {\fill (\x,0) circle (1.9pt);
  \node[below] at (\x,-.07) {$\lab$};}
\node[align=center] at (2.5,-.78)
 {Common optimal potential $f(t)=-\log t$};
\end{tikzpicture}
\caption{Metric additivity along a refinement chain.
The horizontal arrangement is schematic: the lengths
represent Wasserstein distances between probability
measures, rather than ground distances between
individual matching thresholds.}
\label{fig:triangle}
\end{figure}
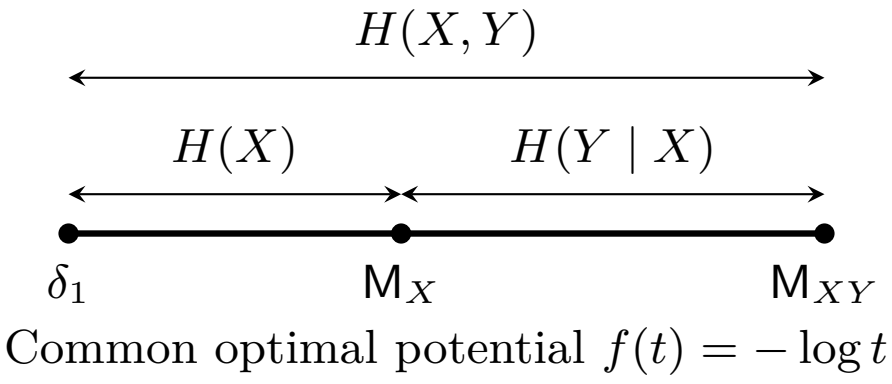

By Theorem~\ref{thm:entropy} and \eqref{eq:condW}, equation \eqref{eq:triangle} is the grouping property $H(X,Y)=H(X)+H(Y\mid X)$. Stochastic ordering yields additivity (Figure~\ref{fig:triangle}), and mass-scale neutrality accounts for probability-weighted conditional aggregation. For $R\preceq_{\rm st}S$, complementary slackness with $f(t)=-\log t$ characterizes optimal couplings as those concentrated on $\{(a,b):a\leq b\}$.

As an illustration, suppose $X$ has two equally probable
outcomes, with $Y$ conditionally equiprobable on two
outcomes given the first and deterministic given the second.
Then $\M_X=\delta_{1/2}$ and
$\M_{XY}=\tfrac12\delta_{1/4}+\tfrac12\delta_{1/2}$.
Transporting half the mass from $1/4$ to $1/2$ and leaving
the rest in place gives the additional distance
$H(Y\mid X)=\frac12\log 2$. By metric additivity,
$H(X,Y)=\log 2+\frac12\log 2$.

Expansibility (invariance to adding zero-probability
outcomes) follows directly from the construction of $\M_X$,
and relabeling also leaves it unchanged. Continuity and maximality at uniformity follow from
the continuous extension and strict concavity of $-p\log p$,
respectively.

\subsection{Refinement chains and comparisons of partitions}\label{sec:refinementchains}

The grouping property can be viewed as the simplest instance of a more general refinement operation. Let $\mathcal P$ be a finite measurable partition of $\Omega$ and let $\mathcal P(\omega)$ denote the cell containing $\omega$. Write $p_{\mathcal P}(\omega)=P(\mathcal P(\omega))$, $\M_{\mathcal P}=\law(p_{\mathcal P})$ and $H(\mathcal P)$ for the entropy of the cell label. Zero-probability cells may be discarded in defining the law. Write $\mathcal P\preceq\mathcal Q$ if $\mathcal Q$ refines $\mathcal P$, that is, every cell of $\mathcal Q$ is contained in a cell of $\mathcal P$. Conditional entropy $H(\mathcal Q\mid\mathcal P)$ is that of the corresponding cell labels. Because refinement successively reduces the realized matching thresholds, the ordered-chain geometry suggests that a common coupling should account for the information acquired at every stage. The following result identifies the distances along a finite refinement chain with the conditional entropies of its successive observations.

\begin{theorem}[Geometry of finite refinement chains]\label{thm:refinechain}
Let $\mathcal P_0\preceq\cdots\preceq\mathcal P_m$ be a finite chain of refinements. Under the normalized measurement requirements of Theorem~\ref{thm:group},
\[
 \M_{\mathcal P_m}\preceq_{\rm st}\cdots\preceq_{\rm st}\M_{\mathcal P_0}\preceq_{\rm st}\delta_1.
\]
For each $0\leq i<j\leq m$,
\begin{align}
 \mathcal D(\M_{\mathcal P_j},\M_{\mathcal P_i})
 &=\W(\M_{\mathcal P_j},\M_{\mathcal P_i})\notag\\
 &= H(\mathcal P_j\mid\mathcal P_i)
 = H(\mathcal P_j)-H(\mathcal P_i)\notag\\
 &=\sum_{k=i+1}^j H(\mathcal P_k\mid\mathcal P_{k-1}).\label{eq:refinechain}
\end{align}
The joint law of the realized thresholds $(p_{\mathcal P_0},\ldots,p_{\mathcal P_m})$ induces optimal couplings for all pairs. The common dual potential for the finer-to-coarser orientation is $f(t)=-\log t$.
\end{theorem}
\begin{proof}
For each realization outside the union of the null cells, $\mathcal P_j(\omega)\subseteq\mathcal P_i(\omega)$ for $i<j$, whence $0<p_{\mathcal P_j}(\omega)\leq p_{\mathcal P_i}(\omega)\leq1$. This gives the stochastic ordering. The joint law of these thresholds is ordered, so the argument of Theorem~\ref{thm:orderedchain} establishes simultaneous optimality and additivity. In particular,
\begin{align*}
 \W(\M_{\mathcal P_j},\M_{\mathcal P_i})
 &=\E\log\frac{p_{\mathcal P_i}}{p_{\mathcal P_j}}
 =H(\mathcal P_j)-H(\mathcal P_i).
\end{align*}
If $C_j\subseteq C_i$ are cells of $\mathcal P_j$ and $\mathcal P_i$ with $P(C_j)>0$, the conditional probability of $C_j$ given $C_i$ is $P(C_j)/P(C_i)$. By scale neutrality, the ground distance between the two thresholds equals minus the logarithm of this conditional probability. Taking the expectation gives $H(\mathcal P_j\mid\mathcal P_i)$, by Theorem~\ref{thm:entropy} applied to each conditional law. Summing successive distances and using \eqref{eq:orderedchain} proves the final equality without assuming the multi-stage entropy chain rule.
\end{proof}

For the partitions generated by the successive vectors $(X_1,\ldots,X_j)$, starting with the trivial partition, \eqref{eq:refinechain} gives the usual Shannon chain rule. Each summand is the distance associated with an additional observation, and the same potential certifies all these distances. Additivity along partition refinements is familiar from entropy-based partition metrics (see \citealp{meila2007}); here the objects compared are distributions of matching thresholds rather than the partitions themselves.

How does this distance relate to partition metrics when neither partition refines the other? Let $\mathcal P\vee\mathcal Q$ denote the common refinement consisting of the nonempty intersections of their cells. Although the two original partitions need not be comparable, each is nested with this common refinement. The following bounds use these two ordered comparisons to constrain the distance between the original threshold distributions.

\begin{proposition}[Comparisons beyond nested partitions]\label{prop:partitionbounds}
For finite partitions $\mathcal P,\mathcal Q$ of the same probability space,
\begin{equation}\label{eq:partitionbounds}
 |H(\mathcal P)-H(\mathcal Q)|
 \leq\W(\M_{\mathcal P},\M_{\mathcal Q})
 \leq H(\mathcal P\mid\mathcal Q)+H(\mathcal Q\mid\mathcal P).
\end{equation}
Both inequalities hold with equality if the partitions are nested.
\end{proposition}
\begin{proof}
The lower bound follows from the reverse triangle inequality and Theorem~\ref{thm:entropy}, with reference distribution $\delta_1$. For the upper bound, put $\mathcal J=\mathcal P\vee\mathcal Q$. The triangle inequality and Theorem~\ref{thm:refinechain} give
\begin{align*}
 \W(\M_{\mathcal P},\M_{\mathcal Q})
 &\leq\W(\M_{\mathcal P},\M_{\mathcal J})+\W(\M_{\mathcal J},\M_{\mathcal Q})\\
 &=H(\mathcal Q\mid\mathcal P)+H(\mathcal P\mid\mathcal Q),
\end{align*}
since, given the cell of one partition, identifying the intersection cell is equivalent to identifying the cell of the other. When the partitions are nested, the common refinement equals the finer partition and one of the two conditional entropies is zero. Theorem~\ref{thm:refinechain} then identifies both bounds with the distance.
\end{proof}

The upper bound is the variation of information (the Rokhlin distance; \citealp{meila2007}). The mapping $\mathcal P\mapsto\M_{\mathcal P}$ can contract this distance. For example, the partitions induced by two independent fair binary variables have identical threshold laws $\delta_{1/2}$ but variation of information $2\log 2$. Thus the geometry yields only a pseudometric on partitions: it retains the probabilities of the cells, but not their identities or relationships with cells of another partition. This limitation is distinct from the agreement of compatible metrics on ordered pairs.

\subsection{Why the scale-neutral geometry?}\label{sec:alternativegeometry}

The preceding results isolate two distinct ingredients in Shannon entropy: the scale-neutral ground geometry and the arithmetic aggregation forced by compatibility. To clarify their roles, I consider what happens when one of them is changed. This comparison concerns known entropy functionals, rather than proposing new information measures.

Suppose first that mass-scale neutrality is replaced by scale covariance of degree $\beta\in\mathbb R$: $d(sa,sb)=s^\beta d(a,b)$ for $a,b,s\in\mathcal T$. Retain threshold additivity. The degree zero case is the original requirement (G2). The following result characterizes the resulting family of ground metrics before any aggregation across possible outcomes is considered.
\begin{proposition}[Scale-covariant ground metrics]\label{prop:scale-covariance}
A metric on $\mathcal T$ satisfies (G1) and scale covariance of degree $\beta$ if and only if, for some $\kappa>0$,
\begin{equation}\label{eq:power-metric}
 d(a,b)=\begin{cases}
 \dfrac{\kappa}{|\beta|}|a^\beta-b^\beta|,&\beta\ne0,\\[4pt]
 \kappa|\log a-\log b|,&\beta=0.
 \end{cases}
\end{equation}
\end{proposition}
\begin{proof}
The argument for Theorem~\ref{thm:ground} establishes that $g(a)=d(a,1)$ is strictly decreasing and that $d(a,b)=|g(a)-g(b)|$. For $a,b\in\mathcal T$, threshold additivity and scale covariance yield
\[
 g(ab)=g(b)+b^\beta g(a).
\]
Interchanging $a$ and $b$ gives $(1-b^\beta)g(a)=(1-a^\beta)g(b)$. If $\beta\ne0$, fix any $b\in(0,1)$ to obtain $g(a)=\kappa(1-a^\beta)/\beta$, where $\kappa=\beta g(b)/(1-b^\beta)>0$. If $\beta=0$, Theorem~\ref{thm:ground} applies. Conversely, each expression in \eqref{eq:power-metric} is a metric obtained by an injective monotone coordinate, is threshold additive, and satisfies the stated covariance by direct substitution.
\end{proof}

Normalize $\kappa=1$ and write $d_\beta$ for the metric in \eqref{eq:power-metric}. Its length measure on positive mass levels is $\mu_\beta(dt)=t^{\beta-1}dt$; the identity $\mu_\beta(sE)=s^\beta\mu_\beta(E)$ follows by substitution. Only for $\beta=0$ is this measure invariant under the group operation, and hence Haar measure. Retaining (D1) and (D2), the agreement characterization in Theorem~\ref{thm:aggregation} gives, for $q=1+\beta>0$, $q\ne1$,
\begin{equation}\label{eq:tsallis-distance}
 \mathcal D(\M_X,\delta_1)=W_{1,d_{q-1}}(\M_X,\delta_1)
 =\sum_{x:p_x>0}p_x\frac{1-p_x^{q-1}}{q-1}
 =\frac{1-\sum_xp_x^q}{q-1}.
\end{equation}
The last expression is Tsallis entropy, denoted by $T_q(X)$ \citep{tsallis1988}, with Shannon entropy as its limit at $q=1$. The ordinary Euclidean mass metric corresponds to $q=2$ and gives the probability that two independent draws from the distribution differ. The integration of the marginal transportation cost can also be expressed against $\mu_{q-1}$ instead of $\mu$ in \eqref{eq:entropyV}.

All the metrics in \eqref{eq:power-metric} are threshold additive, so metric additivity along refinement chains persists. What changes is the comparison between an original mass scale and a conditional one. For an initial matching mass $p>0$ and a further matching proportion $r>0$,
\[
 d_\beta(pr,1)=d_\beta(p,1)+p^\beta d_\beta(r,1).
\]
Evaluating this equality at the realized matching thresholds for $(X,Y)$ and taking the expectation yields
\begin{equation}\label{eq:tsallis-grouping}
 T_q(X,Y)=T_q(X)+\sum_{x:p_x>0}p_x^q T_q(Y\mid X=x).
\end{equation}
The factor $p_x^q$ combines the ordinary probability weight $p_x$ and the geometric scaling factor $p_x^{q-1}$. The special feature of the Haar geometry is that this latter factor is one. Thus the ordinary probability-weighted conditional term in Shannon's grouping property depends on scale neutrality, rather than merely on metric additivity.

Alternatively, retain the logarithmic ground metric but change the manner in which the distances are aggregated. Write $I_X=-\log p_X$. For $q>0$, $q\ne1$, exponential quasi-arithmetic aggregation gives R\'enyi entropy \citep{renyi1961},
\[
 H_q^{\rm R}(X)=\frac{1}{1-q}\log\E\exp((1-q)I_X)
 =\frac{1}{1-q}\log\sum_xp_x^q.
\]
The affine quasi-arithmetic generator instead gives the arithmetic mean $H(X)=\E I_X$. By Theorem~\ref{thm:aggregation}, the R\'enyi functional for $q\ne1$ cannot be represented for every finite $X$ as a distance from $\M_X$ to $\delta_1$ under a metric satisfying (D1) and (D2) with the logarithmic ground metric. Indeed, these requirements force the Shannon value, and on a nonuniform distribution with positive unequal masses the strict Jensen inequality for the exponential gives a different value. Equivalently, R\'enyi entropy is a nonlinear transformation of the power-metric distance in \eqref{eq:tsallis-distance}. These two routes to alternative entropies distinguish changing the measurement of a reduction in matchable mass from changing the aggregation of the same reductions. In the remainder of the paper I return to the normalized scale-neutral geometry $d=d_0$.

\section{Relative entropy and binary experiments}\label{sec:relative}

The preceding analysis measures uncertainty under a specified probability law. Can the same geometry measure information for distinguishing competing laws? In a binary experiment, mass matchable at identical observations under $P$ and $Q$ contributes to the difficulty of discrimination. Following the partial-matching interpretation of the Neyman--Pearson lemma in \citet{tabri2026np}, I retain the entire profile of maximal matches across relative mass scales.

For $P\ll Q$ on a common measurable space
$(\Omega,\mathcal F)$, let $L=dP/dQ$ and assume that
the relative entropy $\KL(P\Vert Q)=\int\log L\,dP$
is finite. Define the \emph{matching profile} by
\begin{equation}\label{eq:profile}
 M_{P,Q}(\lambda)
 =\sup_{0\leq\gamma\leq P,\ \gamma\leq\lambda Q}
 \gamma(\Omega)
 =\int\min\{L,\lambda\}\,dQ,\; \lambda>0.
\end{equation}
It gives the maximal mass matchable at identical
observations between $P$ and $\lambda Q$, attained by
the measure with density $\min\{L,\lambda\}$ relative
to $Q$. The matching profile is continuous,
nondecreasing and concave, with limits zero and one
as $\lambda$ tends to zero and infinity, respectively.
Consequently, it is the CDF of a unique probability
measure $\mathsf R_{P,Q}$ on $(0,\infty)$, which I call
the \emph{matching-profile distribution}. The geometry
of Section~\ref{sec:aggregation} thus applies even to
experiments with different observation spaces.

As in Section~\ref{sec:thresholds}, I identify a benchmark probability distribution. When $P=Q$, the profile is $b(\lambda)=1\wedge\lambda$, the CDF of $\mathsf U$, uniform on $(0,1)$. Because $M_{P,Q}\leq b$, we have $\mathsf U\preceq_{\rm st}\mathsf R_{P,Q}$. Distance from $\mathsf U$ measures departure from complete matchability. The following result identifies this distance, under every compatible metric satisfying Theorem~\ref{thm:aggregation}, with relative entropy.

\begin{theorem}[Relative entropy as distance]\label{thm:kl}
Under the stated conditions, $\mathsf R_{P,Q}\in\mathcal P_1^d$, and
\begin{align}
 \KL(P\Vert Q)=\mathcal D(\mathsf R_{P,Q},\mathsf U)& =\W(\mathsf R_{P,Q},\mathsf U)\notag\\
 &=\int_0^\infty[b(\lambda)-M_{P,Q}(\lambda)]\frac{d\lambda}{\lambda}.
 \label{eq:kl}
\end{align}
\end{theorem}
\begin{proof}
Take $X\sim P$ and $U\sim\mathsf U$ independent. Since $0<L(X)<\infty$ almost surely under $P$,
\[
 \Pr(UL(X)\leq\lambda)=\E_P\min\{1,\lambda/L(X)\}=M_{P,Q}(\lambda).
\]
Hence $\mathsf R_{P,Q}=\law(UL(X))$. The negative part of $\log L$ is integrable under $P$ since $-z\log z\leq 1/e$ for $z\in[0,1]$, and finite KL ensures integrability of its positive part. Also $\E|\log U|=1$. The logarithmic mean of $\mathsf R_{P,Q}$ is therefore $\KL(P\Vert Q)-1$, whereas that of $\mathsf U$ is $-1$. Because $\mathsf U\preceq_{\rm st}\mathsf R_{P,Q}$,
Theorem~\ref{thm:aggregation} identifies the distance
under every compatible metric with the difference
in logarithmic means, which is $\KL(P\Vert Q)$.
Because $M_{P,Q}\leq b$, the absolute value in \eqref{eq:cdf}
can be removed to obtain \eqref{eq:kl}.
\end{proof}
The integral in \eqref{eq:kl} is a special case of the
classical integral representations of $f$-divergences
\citep[Eq.~(24)]{reid2011}. Moreover, the logarithmic
pushforward of $\mathsf R_{P,Q}$ is the law of
$\log L(X)-E$, with $X\sim P$ and $E$ an independent
standard exponential. For mutually absolutely continuous
hypotheses, this is the perfected log-likelihood-ratio
distribution of \citet{mu2021}, whose Theorem~3
characterizes Blackwell dominance by stochastic ordering
of these distributions. In their setting,
Theorem~\ref{thm:aggregation} thus identifies Blackwell
comparability as precisely the condition for agreement
of compatible metrics.

Rather than a new characterization of the profile distribution or its order, the contribution here is a common metric geometry for
Shannon and relative entropy, with its invariant length
measure characterized independently of either functional.
Whereas $\M_X$ records the matchable mass of a realized
event, $\mathsf R_{P,Q}$ captures the entire profile of
scaled matches. Shannon entropy integrates the expected shadow price
against Haar measure $dt/t$ on the multiplicative
group $(0,\infty)$ restricted to $(0,1]$, while
relative entropy integrates the matching deficit
against the same measure on the full group.

In particular, the integral in \eqref{eq:kl} is the $L^1(\mu)$ distance between $M_{P,Q}$ and $b$, with $\mu$ defined in \eqref{eq:haar}.

The two entropy representations also overlap in a particular binary experiment. For the joint law of $(X,X)$ and the product of its two marginals, the likelihood ratio evaluated under the joint law is $1/p_X$. Thus $H(X)=\W(\law(U/p_X),\mathsf U)$ is also obtained from Theorem~\ref{thm:kl}, with $U$ independent of $X$ and uniform on $(0,1)$.

\subsection{Data processing and the chain rule}

\begin{figure}[t]
\centering
\begin{tikzpicture}[x=1cm,y=1cm,>=stealth,font=\footnotesize]
\draw[very thick] (0,0)--(2.9,0)--(5.8,0);
\draw[<->] (0,.30)--(2.9,.30) node[midway,above] {$\KL(PK\Vert QK)$};
\draw[<->] (2.9,.30)--(5.8,.30) node[midway,above] {Information loss};
\draw[<->] (0,1.04)--(5.8,1.04) node[midway,above] {$\KL(P\Vert Q)$};
\foreach \x/\lab in {0/{\mathsf U},2.9/{\mathsf R_{PK,QK}},5.8/{\mathsf R_{P,Q}}}
 {\fill (\x,0) circle (1.8pt);\node[below] at (\x,-.06) {$\lab$};}
\draw[->] (5.65,-.82)--(3.05,-.82) node[midway,below] {Data processing};
\end{tikzpicture}
\caption{Metric additivity under data processing. The processed profile distribution lies metrically between the original distribution and the uninformative benchmark. As in Figure~\ref{fig:triangle}, the horizontal arrangement is schematic and the lengths represent distributional Wasserstein distances, not distances between individual mass scales.}
\label{fig:processing}
\end{figure}
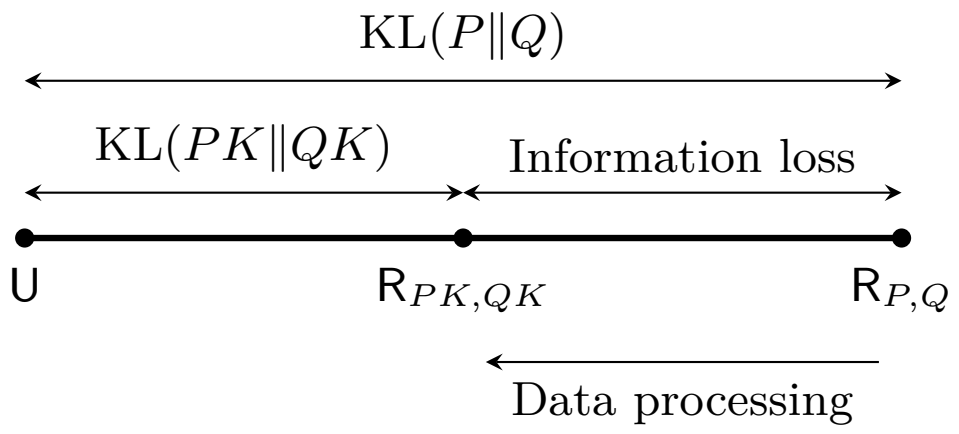

Just as the geometry identifies the information acquired
through successive observations, it also provides a way
of measuring the information lost through data processing.
Pushing a feasible common submeasure in \eqref{eq:profile}
through a Markov kernel $K$ preserves domination and total
mass. Hence $M_{P,Q}\leq M_{PK,QK}\leq b$, or
$\mathsf U\preceq_{\rm st}\mathsf R_{PK,QK}
\preceq_{\rm st}\mathsf R_{P,Q}$.
The intermediate law has finite logarithmic moment by an
ordered quantile coupling with the two endpoints.
The representation as $\law(UL(X))$ in the proof of Theorem~\ref{thm:kl} holds without assuming
finite relative entropy, so the processed divergence is
finite. Theorem~\ref{thm:aggregation} and metric additivity
therefore give
\begin{equation}\label{eq:dpi}
 \KL(P\Vert Q)-\KL(PK\Vert QK)
 =\W(\mathsf R_{P,Q},\mathsf R_{PK,QK}).
\end{equation}
Whereas refinement increases distance from the benchmark
for certainty, data processing decreases distance from
the uninformative benchmark. In both cases, a common
optimal potential certifies metric additivity: $f(t)=\log t$ for the larger-to-smaller orientation in \eqref{eq:dpi} (Figure~\ref{fig:processing}). All compatible metrics agree on the distances along this ordered chain.

For joint laws on standard Borel spaces, applying
\eqref{eq:dpi} to projection onto $X$ identifies
$\E_{P_X}\KL(P_{Y\mid X}\Vert Q_{Y\mid X})$ as the
distance between the joint and marginal matching-profile
distributions, by the classical relative entropy chain rule. This interpretation uses the classical chain rule rather than providing a separate axiomatic characterization of it.

Iterating \eqref{eq:dpi} along a finite sequence of Markov kernels yields a stochastically ordered chain of profile distributions. By Theorem~\ref{thm:orderedchain}, the sum of the successive distances equals the distance between the endpoints, and a common optimal coupling of the profile laws and a common dual potential exist. This is a consequence in the space of mass scales; it need not furnish compatible couplings of the original observations.

\subsection{Information indistinguishability}\label{sec:indistinguishability}

As emphasized by \citet[Section~3]{soofi1995}, statistical
procedures may behave differently under equally
distinguishable alternatives. The geometry developed here
provides a way of quantifying such differences.

The information-sphere analogy of \citet[Definition~2.1]{soofi1995} concerns distributions at a common relative entropy from a maximum-entropy reference within a constrained class. Since relative entropy here is the distance from a common uninformative benchmark, the analogy acquires a metric interpretation in the space of matching-profile distributions, without requiring a maximum-entropy reference. The question is whether distances between points on this sphere can reveal statistically meaningful differences between the corresponding experiments.

\begin{figure}[t]
\centering
\begin{tikzpicture}[x=1cm,y=1cm,font=\footnotesize]
\draw[dashed] (0,0) circle (1.65);
\coordinate (U) at (0,0);
\coordinate (A) at (138:1.65);
\coordinate (B) at (38:1.65);
\draw (U)--(A) node[pos=.53,below left=-1pt] {$c$};
\draw (U)--(B) node[pos=.53,below right=-1pt] {$c$};
\draw[very thick,densely dotted] (A)--(B) node[midway,above] {$\rho(\mathcal E_1,\mathcal E_2)$};
\fill (U) circle (1.8pt) node[below] {$\mathsf U$};
\fill (A) circle (1.8pt) node[above left] {$\mathsf R_1$};
\fill (B) circle (1.8pt) node[above right] {$\mathsf R_2$};
\node[align=center] at (0,-2.01) {Common relative entropy $c$};
\end{tikzpicture}
\caption{Information indistinguishability in the matching-profile space. Distinct profile distributions may be at the same distance $c$ from the uninformative benchmark. The circle and connecting segments are schematic; they do not imply a Euclidean embedding or that the Wasserstein space is Euclidean.}
\label{fig:idsphere}
\end{figure}
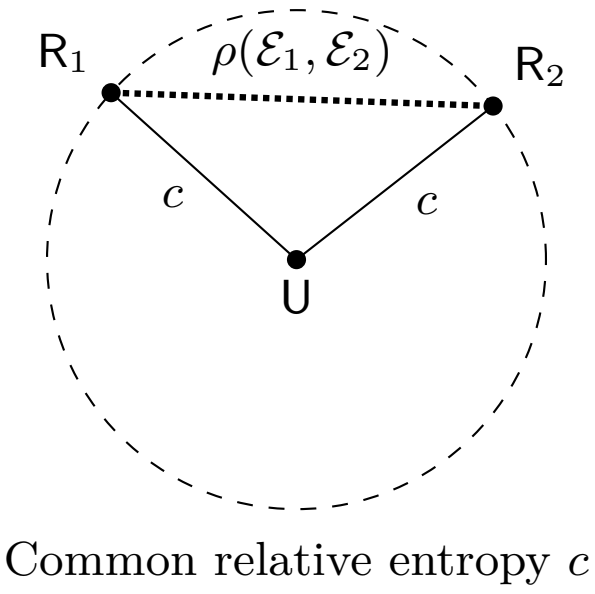

For two binary experiments $\mathcal E_i=(Q_i,P_i)$,
$i=1,2$, satisfying the conditions of
Theorem~\ref{thm:kl}, denote their matching profiles and profile
distributions by $M_i$ and $\mathsf R_i$. Define
\begin{equation}\label{eq:rho}
 \rho(\mathcal E_1,\mathcal E_2)=\W(\mathsf R_1,\mathsf R_2)
 =\int_0^\infty |M_1-M_2|\frac{d\lambda}{\lambda}.
\end{equation}
This is a metric on profile distributions and a
pseudometric on experiments, which need not share an
observation space. Equal relative entropy determines the distance from $\mathsf U$ but not, in general, the location on the sphere (Figure~\ref{fig:idsphere}).

When their relative entropies coincide, subtracting the two representations in \eqref{eq:kl} gives
\[
 \int_0^\infty [M_1(\lambda)-M_2(\lambda)]\frac{d\lambda}{\lambda}=0.
\]
Hence
the lower bound in Theorem~\ref{thm:aggregation} vanishes
through cancellation of opposite-signed profile
discrepancies, whereas $\rho(\mathcal E_1,\mathcal E_2)$ retains their magnitude.

To interpret this separation statistically, recall that
the minimum weighted error for testing $Q_i$ against
$P_i$ is
\begin{equation}\label{eq:weighted}
 M_i(\lambda)=\inf_\varphi
 \{\E_{P_i}(1-\varphi)+\lambda\E_{Q_i}\varphi\},
\end{equation}
by pointwise minimization, where the infimum is over randomized tests $\varphi:\Omega_i\to[0,1]$.
The Neyman--Pearson power envelope
$\beta_i(\alpha)=\sup\{\E_{P_i}\varphi:
\E_{Q_i}\varphi\leq\alpha\}$ satisfies
$\beta_i(\alpha)=\inf_{\lambda\geq0}
\{1-M_i(\lambda)+\lambda\alpha\}$ and
$M_i(\lambda)=\inf_{0\leq\alpha\leq1}
\{1-\beta_i(\alpha)+\lambda\alpha\}$
\citep{reid2011,tabri2026np}.
These classical relations follow from Neyman--Pearson optimality with boundary randomization. The comparison of minimum weighted testing risks is the binary decision-theoretic comparison associated with the classical theory of experiments \citep{blackwell1953}. Thus $\rho(\mathcal E_1,\mathcal E_2)=0$ exactly when the power envelopes agree.
For equal-KL experiments with $\rho(\mathcal E_1,\mathcal E_2)>0$, the positive
and negative parts of the profile difference each have
logarithmically weighted integral $\rho(\mathcal E_1,\mathcal E_2)/2$. Consequently,
the weighted-risk ranking reverses with $\lambda$, and
neither power envelope dominates the other. The distance
thus quantifies testing discrepancies without implying
a uniform preference.

The distance also controls the magnitude of these
discrepancies. For equal-KL experiments, put
$h(s)=M_1(e^s)-M_2(e^s)$.
Each log-scale profile has derivative
$e^s Q_i(L_i>e^s)\in[0,1]$ almost everywhere, where
$L_i=dP_i/dQ_i$, so $h$ is 1-Lipschitz.
Because the positive and negative parts of $h$ each
integrate to $\rho(\mathcal E_1,\mathcal E_2)/2$, the Lipschitz bound implies
$\sup_s|h(s)|\leq\sqrt{\rho(\mathcal E_1,\mathcal E_2)/2}$: a peak of absolute
height $v$ requires an area of at least $v^2$.
The infimum representation of the power envelopes
therefore gives
 \begin{equation}\label{eq:powerbound}
 \sup_{\alpha\in[0,1]} |\beta_1(\alpha)-\beta_2(\alpha)|
 \leq\sqrt{\rho(\mathcal E_1,\mathcal E_2)/2}.
\end{equation}
Hence geometric proximity among equally distinguishable
alternatives ensures uniformly similar optimal testing
powers, which can inform the calibration of alternatives
in power studies. I next consider a design problem in
which it is desirable to exploit, rather than reduce,
these differences.

\section{Wasserstein diagnostics for experimental design}
\label{sec:design}

How should a statistician choose among equally informative
designs? Consider a finite collection $\mathcal A$ of binary
experiments with matching profiles $M_a$ and associated
matching-profile distributions $\mathsf R_a$ having finite
absolute logarithmic first moments. The lower envelope
$M_\star(\lambda)=\min_{a\in\mathcal A}M_a(\lambda)$
represents the best attainable weighted risk if the design
could be chosen separately at each error weight.
It is a continuous, nondecreasing, concave CDF with
associated probability measure $\mathsf R_\star$.
Its absolute logarithmic first moment is finite because
$M_\star(\lambda)\leq b(\lambda)\leq\lambda$ and its upper
tail is bounded by the sum of the candidates' tails.
Thus, $\mathsf R_\star$ provides an ideal design benchmark,
which need not correspond to a feasible design.

Because $\mathsf U\preceq_{\rm st}\mathsf R_a
\preceq_{\rm st}\mathsf R_\star$, metric additivity gives
\[
 \W(\mathsf R_a,\mathsf R_\star)
 =\W(\mathsf U,\mathsf R_\star)-\KL(P_a\Vert Q_a).
\]
Minimizing distance from the ideal benchmark is therefore
equivalent to maximizing relative entropy. Changing the
benchmark alone does not resolve information
indistinguishability.

\begin{figure}[t]
\centering
\begin{tikzpicture}[x=1.38cm,y=2.95cm,>=stealth,font=\footnotesize]
\fill[gray!10] (1,0) rectangle (3,1.06);
\fill[gray!38] (1,.65)--(2,.90)--(3,1)--(3,.90)--(2,.70)--(1,.40)--cycle;
\draw[->] (0,0)--(4.4,0) node[right] {$\lambda$};
\draw[->] (0,0)--(0,1.13) node[above] {$M(\lambda)$};
\draw[densely dotted] (0,1)--(4.15,1);
\node[left] at (0,1) {$1$};
\node[below left] at (0,0) {$0$};
\draw[dashed] (1,0)--(1,1.06);
\draw[dashed] (3,0)--(3,1.06);
\node[below] at (1,0) {$\ell$};
\node[below] at (3,0) {$u$};
\draw[thick] (0,0)--(1,.65)--(2,.90)--(3,1)--(4.15,1);
\draw[thick,dashed] (0,0)--(1,.40)--(2,.70)--(3,.90)--(4,1)--(4.15,1);
\draw[<->] (1,-.20)--(3,-.20) node[midway,below] {Relevant error weights};
\node[anchor=west] at (2.05,.45) {\scriptsize Localized discrepancy};
\draw[thin,->] (2.15,.51)--(1.75,.72);
\node[above] at (1.65,.84) {$M_a$};
\node[below right] at (3.15,.91) {$M_\star$};
\end{tikzpicture}
\caption{Localization of design regret. The darker shaded region between a feasible matching profile and the ideal lower boundary indicates the discrepancies retained over $\mathcal I=[\ell,u]$. The profiles are schematic; the horizontal coordinate is $\lambda$, and the regret in \eqref{eq:regret} measures this region with respect to $d\lambda/\lambda$, not ordinary Euclidean area.}
\label{fig:localization}
\end{figure}
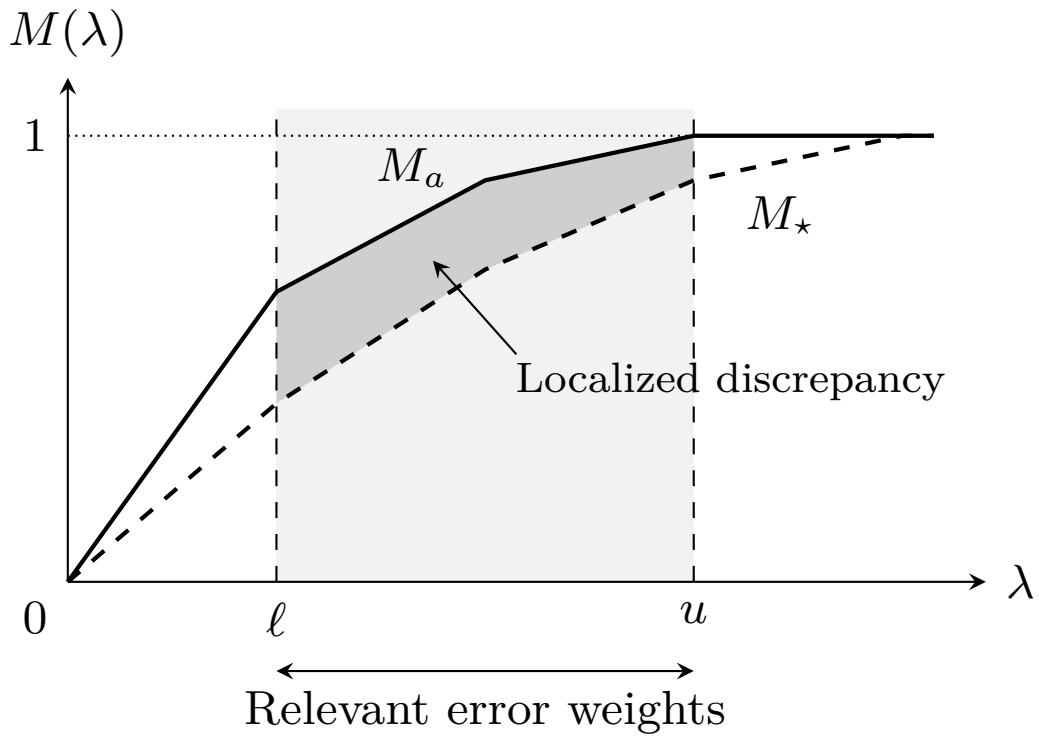

Section~\ref{sec:indistinguishability} suggests a way forward: if only certain
error weights are relevant to the statistical purpose,
the offsetting risk discrepancies outside that range
need not enter the comparison. Suppose the relevant
weights form an interval $\mathcal I=[\ell,u]\subset(0,\infty)$,
with $\ell<u$. The difference
$M_a(\lambda)-M_\star(\lambda)$ measures the regret from
committing to design $a$ at weight $\lambda$.
To restrict attention to such regrets within $\mathcal I$,
define the clipping map
$C_{\mathcal I}(z)=\max\{\ell,\min\{z,u\}\}$ and write
$R^{\mathcal I}$ for the pushforward of $R$ under this map.
Figure~\ref{fig:localization} illustrates the discrepancies retained by this operation. The following result characterizes integrated testing
regret as a distance in the localized geometry.

\begin{proposition}[Localized design regret]\label{prop:design}
For every $a\in\mathcal A$,
\begin{align}
 G_{\mathcal I}(a)&:=\W(\mathsf R_a^{\mathcal I},\mathsf R_\star^{\mathcal I})=\int_\ell^u [M_a(\lambda)-M_\star(\lambda)]\frac{d\lambda}{\lambda}.\label{eq:regret}
\end{align}
The same value is obtained with every compatible metric satisfying the requirements of Theorem~\ref{thm:aggregation}.
\end{proposition}

\begin{proof}
For any distribution $R$, the CDF of $R^{\mathcal I}$
is zero below $\ell$, equals $F_R$ on $[\ell,u)$,
and is one at and above $u$. Thus, the difference
between the clipped CDFs is $M_a-M_\star$ on $[\ell,u)$
and zero elsewhere. Because $M_a\geq M_\star$,
equation \eqref{eq:cdf} gives the stated integral representation.
Moreover, the clipping map is nondecreasing and hence
preserves stochastic order, so
$\mathsf R_a^{\mathcal I}\preceq_{\rm st}
\mathsf R_\star^{\mathcal I}$.
Theorem~\ref{thm:aggregation} therefore gives agreement of compatible metrics.
\end{proof}

Minimizing $G_{\mathcal I}(a)$ projects the localized ideal
distribution onto the set of localized feasible
matching-profile distributions. Under zero--one loss
with prior odds $\lambda=\pi_0/\pi_1$, the Bayes risk
is $B_a(\lambda)=M_a(\lambda)/(1+\lambda)$.
Proposition~\ref{prop:design} thus identifies
$G_{\mathcal I}(a)$, up to a constant of proportionality,
with expected Bayes-risk regret under a density
proportional to $(1+\lambda)/\lambda$ on $\mathcal I$.
Because the benchmark risk is independent of $a$,
minimizing this distance is equivalent to minimizing
expected Bayes risk under that density. Integrated
risk minimization is familiar in Bayesian design
\citep{chaloner1995}; here it emerges from localizing
the geometric comparison.

The interval must therefore reflect the intended testing problems rather than the desired numerical answer. The criterion is not a universal ranking: changing the interval changes which testing problems enter the comparison.

\subsection{Allocating inspections in a lifetime study}

To illustrate the design criterion, consider allocating
inspections of components with unobserved lifetimes to
detect an increase in the failure rate. I construct a
setting in which relative entropy cannot rank the
available allocations.

Consider $Q=\operatorname{Exp}(1)$ and
$P=\operatorname{Exp}(2)$ (rates). Inspecting a component
at time $t>0$ reveals whether it has failed, with
probabilities $q_t=1-e^{-t}$ under the null and
$p_t=1-e^{-2t}$ under the alternative. The relative
entropy of this experiment is
\begin{equation}\label{eq:life}
 D(t)=(1-e^{-2t})\log(1+e^{-t})-te^{-2t}.
\end{equation}

Set $t_E=0.2$. Because $D(2.46)>D(t_E)>D(2.47)$
and $D$ is continuous, by the intermediate value theorem
there exists $t_L\in(2.46,2.47)$ such that
$D(t_L)=D(t_E)=c$. Numerically, $t_L\simeq2.466137676$
and $c\simeq0.063130386$. Their matching profiles
$M_t(\lambda)=\min(p_t,\lambda q_t)
+\min(1-p_t,\lambda(1-q_t))$ cross, with Wasserstein
separation about $0.098192$. The early inspection has
greater power at sufficiently small significance levels
because its largest likelihood ratio $1+e^{-t_E}$
is larger, but the ranking must reverse.

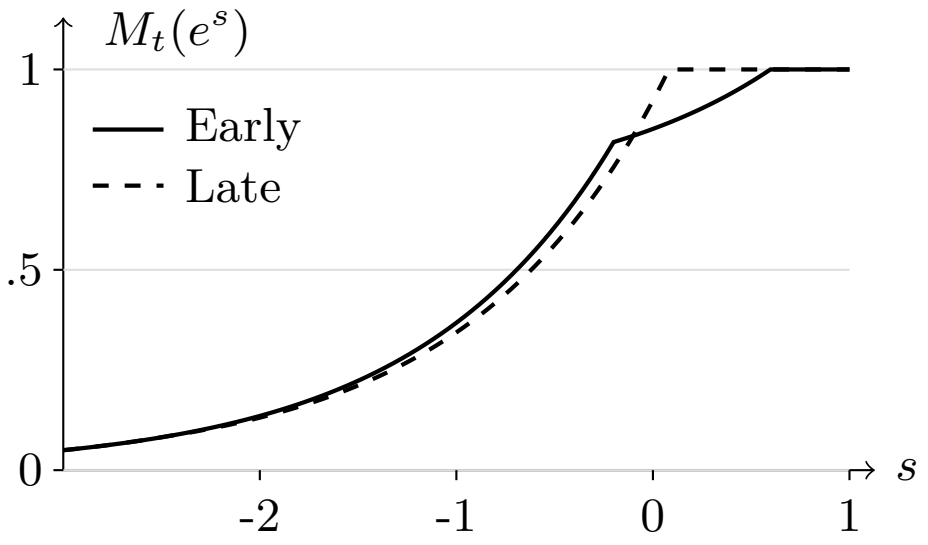
\begin{figure}[t]
\centering
\begin{tikzpicture}[x=1.3cm,y=2.65cm,font=\footnotesize]
\draw[->] (-3,0)--(1.13,0) node[right] {$s$};
\draw[->] (-3,0)--(-3,1.13);
\foreach \y/\lab in {0/0,.5/.5,1/1}{\draw[gray!25] (-3,\y)--(1,\y);\draw (-3.05,\y)--(-3,\y) node[left] {\lab};}
\foreach \x in {-2,-1,0,1}{\draw (\x,0)--(\x,-.025) node[below] {\x};}
\draw[thick] plot coordinates {(-3.000000,0.0497871) (-2.960000,0.0518189) (-2.920000,0.0539337) (-2.880000,0.0561348) (-2.840000,0.0584257) (-2.800000,0.0608101) (-2.760000,0.0632918) (-2.720000,0.0658748) (-2.680000,0.0685632) (-2.640000,0.0713613) (-2.600000,0.0742736) (-2.560000,0.0773047) (-2.520000,0.0804596) (-2.480000,0.0837432) (-2.466138,0.0849122) (-2.440000,0.0871609) (-2.400000,0.0907180) (-2.360000,0.0944202) (-2.320000,0.0982736) (-2.280000,0.1022842) (-2.240000,0.1064585) (-2.200000,0.1108032) (-2.160000,0.1153251) (-2.120000,0.1200316) (-2.080000,0.1249302) (-2.040000,0.1300287) (-2.000000,0.1353353) (-1.960000,0.1408584) (-1.920000,0.1466070) (-1.880000,0.1525901) (-1.840000,0.1588174) (-1.800000,0.1652989) (-1.760000,0.1720449) (-1.720000,0.1790661) (-1.680000,0.1863740) (-1.640000,0.1939800) (-1.600000,0.2018965) (-1.560000,0.2101361) (-1.520000,0.2187119) (-1.480000,0.2276377) (-1.440000,0.2369278) (-1.400000,0.2465970) (-1.360000,0.2566608) (-1.320000,0.2671353) (-1.280000,0.2780373) (-1.240000,0.2893842) (-1.200000,0.3011942) (-1.160000,0.3134862) (-1.120000,0.3262798) (-1.080000,0.3395955) (-1.040000,0.3534547) (-1.000000,0.3678794) (-0.960000,0.3828929) (-0.920000,0.3985190) (-0.880000,0.4147829) (-0.840000,0.4317105) (-0.800000,0.4493290) (-0.760000,0.4676664) (-0.720000,0.4867523) (-0.680000,0.5066170) (-0.640000,0.5272924) (-0.600000,0.5488116) (-0.560000,0.5712091) (-0.520000,0.5945205) (-0.480000,0.6187834) (-0.440000,0.6440364) (-0.400000,0.6703200) (-0.360000,0.6976763) (-0.320000,0.7261490) (-0.280000,0.7557837) (-0.240000,0.7866279) (-0.200000,0.8187308) (-0.200000,0.8187308) (-0.160000,0.8247875) (-0.120000,0.8310914) (-0.080000,0.8376527) (-0.040000,0.8444816) (0.000000,0.8515893) (0.040000,0.8589870) (0.080000,0.8666867) (0.081499,0.8669813) (0.120000,0.8747006) (0.160000,0.8830415) (0.200000,0.8917228) (0.240000,0.9007584) (0.280000,0.9101628) (0.320000,0.9199510) (0.360000,0.9301386) (0.400000,0.9407420) (0.440000,0.9517781) (0.480000,0.9632646) (0.520000,0.9752199) (0.560000,0.9876631) (0.598139,1.0000000) (0.600000,1.0000000) (0.640000,1.0000000) (0.680000,1.0000000) (0.720000,1.0000000) (0.760000,1.0000000) (0.800000,1.0000000) (0.840000,1.0000000) (0.880000,1.0000000) (0.920000,1.0000000) (0.960000,1.0000000) (1.000000,1.0000000)};
\draw[thick,dashed] plot coordinates {(-3.000000,0.0497871) (-2.960000,0.0518189) (-2.920000,0.0539337) (-2.880000,0.0561348) (-2.840000,0.0584257) (-2.800000,0.0608101) (-2.760000,0.0632918) (-2.720000,0.0658748) (-2.680000,0.0685632) (-2.640000,0.0713613) (-2.600000,0.0742736) (-2.560000,0.0773047) (-2.520000,0.0804596) (-2.480000,0.0837432) (-2.466138,0.0849122) (-2.440000,0.0869699) (-2.400000,0.0902250) (-2.360000,0.0936129) (-2.320000,0.0971390) (-2.280000,0.1008091) (-2.240000,0.1046290) (-2.200000,0.1086047) (-2.160000,0.1127427) (-2.120000,0.1170496) (-2.080000,0.1215322) (-2.040000,0.1261978) (-2.000000,0.1310537) (-1.960000,0.1361079) (-1.920000,0.1413683) (-1.880000,0.1468434) (-1.840000,0.1525420) (-1.800000,0.1584731) (-1.760000,0.1646462) (-1.720000,0.1710713) (-1.680000,0.1777586) (-1.640000,0.1847189) (-1.600000,0.1919631) (-1.560000,0.1995030) (-1.520000,0.2073507) (-1.480000,0.2155186) (-1.440000,0.2240198) (-1.400000,0.2328680) (-1.360000,0.2420772) (-1.320000,0.2516623) (-1.280000,0.2616386) (-1.240000,0.2720221) (-1.200000,0.2828292) (-1.160000,0.2940775) (-1.120000,0.3057847) (-1.080000,0.3179698) (-1.040000,0.3306522) (-1.000000,0.3438521) (-0.960000,0.3575907) (-0.920000,0.3718900) (-0.880000,0.3867729) (-0.840000,0.4022631) (-0.800000,0.4183855) (-0.760000,0.4351659) (-0.720000,0.4526311) (-0.680000,0.4708091) (-0.640000,0.4897290) (-0.600000,0.5094209) (-0.560000,0.5299165) (-0.520000,0.5512486) (-0.480000,0.5734512) (-0.440000,0.5965600) (-0.400000,0.6206118) (-0.360000,0.6456452) (-0.320000,0.6717002) (-0.280000,0.6988186) (-0.240000,0.7270436) (-0.200000,0.7564206) (-0.200000,0.7564206) (-0.160000,0.7869965) (-0.120000,0.8188202) (-0.080000,0.8519426) (-0.040000,0.8864168) (0.000000,0.9222979) (0.040000,0.9596433) (0.080000,0.9985129) (0.081499,1.0000000) (0.120000,1.0000000) (0.160000,1.0000000) (0.200000,1.0000000) (0.240000,1.0000000) (0.280000,1.0000000) (0.320000,1.0000000) (0.360000,1.0000000) (0.400000,1.0000000) (0.440000,1.0000000) (0.480000,1.0000000) (0.520000,1.0000000) (0.560000,1.0000000) (0.598139,1.0000000) (0.600000,1.0000000) (0.640000,1.0000000) (0.680000,1.0000000) (0.720000,1.0000000) (0.760000,1.0000000) (0.800000,1.0000000) (0.840000,1.0000000) (0.880000,1.0000000) (0.920000,1.0000000) (0.960000,1.0000000) (1.000000,1.0000000)};
\node[anchor=west] at (-2.9,1.09) {$M_t(e^s)$};
\draw[thick] (-2.85,.85)--(-2.49,.85) node[right] {Early};
\draw[thick,dashed] (-2.85,.71)--(-2.49,.71) node[right] {Late};
\end{tikzpicture}
\caption{Maximal matching profiles for one early or late inspection, in the logarithmic coordinate $s=\log\lambda$. The signed area between the two curves over the whole real line is zero, but their absolute area is about $0.098192$. The left tail extends beyond the displayed range.}\label{fig:profiles}
\end{figure}

Figure~\ref{fig:profiles} illustrates the crossing in logarithmic coordinates.

Suppose $n$ independent components are available, with
$m$ inspected early and $n-m$ late at equal inspection
costs. The failure counts in the two groups are independent
binomials and retain the full likelihood ratio. Let $P_{n,m}$
and $Q_{n,m}$ denote their joint laws. By additivity
of relative entropy under independent sampling,
 \begin{equation}\label{eq:sphere}
 \KL(P_{n,m}\Vert Q_{n,m})=nc,\quad m=0,\ldots,n.
\end{equation}
All $n+1$ experiments thus lie on the same Wasserstein
sphere, with constant normalized information index
$1-e^{-nc}$ using the ID transformation of
\citet{soofi1995}, despite their different null laws.

Write $b_{r,p}(i)$ for the binomial mass function and
put $p_{ij}=b_{m,p_E}(i)b_{n-m,p_L}(j)$, where
$p_E=p_{t_E}$ and $p_L=p_{t_L}$, with $q_{ij}$ defined
analogously. Then
$M_{n,m}(\lambda)=\sum_{i,j}\min(p_{ij},\lambda q_{ij})$.
For $z_{ij}=C_{\mathcal I}(p_{ij}/q_{ij})$,
elementary integration gives
\begin{equation}\label{eq:compute}
 \int_\ell^u M_{n,m}(\lambda)\frac{d\lambda}{\lambda}
 =\sum_{i,j}\left[q_{ij}(z_{ij}-\ell)
 +p_{ij}\log\frac{u}{z_{ij}}\right].
\end{equation}
Minimizing this expression over $m$ minimizes
$G_{\mathcal I}$ in Proposition~\ref{prop:design}
because the integrated lower envelope is common to all
designs. The lower envelope can also be integrated
using likelihood-ratio breakpoints and intersections
of affine profile pieces, so neither a transport solver
nor simulation is required.

\begin{figure}[t]
\centering
\begin{tikzpicture}[x=.104cm,y=37cm,font=\footnotesize]
\draw[->] (0,0)--(52,0) node[right] {$m$};
\draw[->] (0,0)--(0,.074);
\foreach \y/\lab in {0/0,.02/.02,.04/.04,.06/.06}{\draw (-.7,\y)--(0,\y) node[left,xshift=-2pt] {\lab};\draw[gray!25] (0,\y)--(50,\y);}
\foreach \x in {10,20,30,40,50}{\draw (\x,0)--(\x,-.0012) node[below] {\x};}
\draw[thick] plot coordinates {(0,0.008530718) (1,0.003759452) (2,0.003557775) (3,0.002317364) (4,0.004407895) (5,0.007065742) (6,0.010025274) (7,0.014243660) (8,0.016605380) (9,0.019590159) (10,0.023429923) (11,0.025116252) (12,0.027926138) (13,0.031001679) (14,0.032114786) (15,0.034814408) (16,0.037155438) (17,0.037886276) (18,0.040457269) (19,0.042191291) (20,0.042680074) (21,0.045122678) (22,0.046359095) (23,0.046676946) (24,0.049022690) (25,0.049847903) (26,0.050171407) (27,0.052317045) (28,0.052797278) (29,0.053340162) (30,0.055125507) (31,0.055318587) (32,0.056142621) (33,0.057538655) (34,0.057510520) (35,0.058568467) (36,0.059625893) (37,0.059418568) (38,0.060682085) (39,0.061441257) (40,0.061073947) (41,0.062533673) (42,0.063027183) (43,0.062663206) (44,0.064162917) (45,0.064417322) (46,0.064274906) (47,0.065601607) (48,0.065639630) (49,0.065806635) (50,0.066875509)};
\fill (3,.00231736) circle[radius=1.7pt];
\draw[thin] (3,.00231736)--(10,.012) node[right] {$m=3$};
\node[anchor=west] at (1,.072) {$G_{[5,10]}$};
\end{tikzpicture}
\caption{Localized Wasserstein regret for the allocation of 50 independent components between the two exactly equal-KL inspection times.}\label{fig:design}
\end{figure}
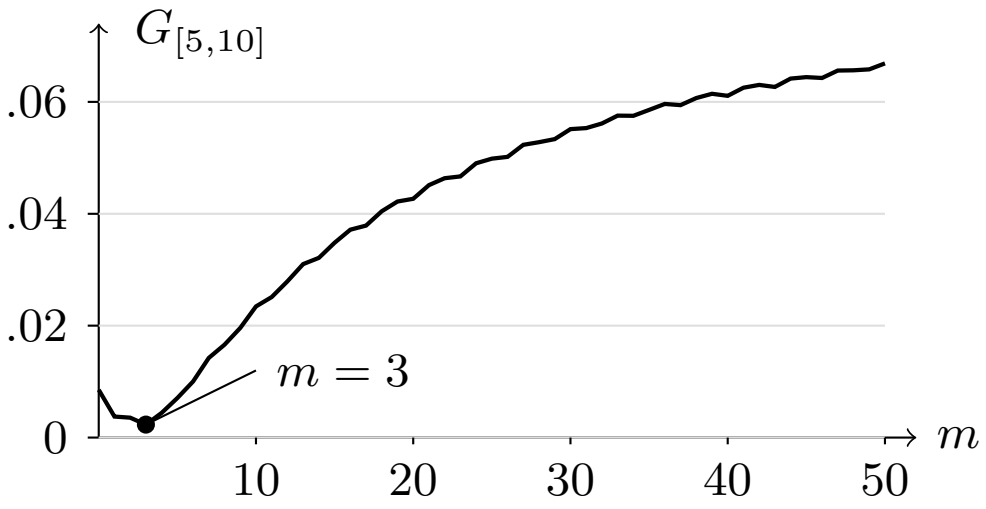

For $n=50$ and the illustrative interval $\mathcal I=[5,10]$,
false declarations receive greater weight than missed
increases (equivalent under zero--one loss to prior
probabilities of the alternative between $1/11$ and $1/6$).
The unique regret-minimizing allocation is $m=3$
(Figure~\ref{fig:design}), reducing regret by about 73\%
relative to the all-late design (Table~\ref{tab:design}).
It also maximizes size-0.05 power among the 51 allocations,
a numerical finding rather than a general implication
of the criterion.

For a separate power-based comparison, the minimum
sample sizes for 0.8 power at size 0.05 are 52 (early only),
42 (late only) and 38 (two early, 36 late; power $0.80245$). These comparisons do not minimize \eqref{eq:regret}.
Thus, although relative entropy cannot rank allocations
at a fixed sample size, combining inspection times can
improve testing performance. The optimal allocation
depends on the decision interval, available designs,
and assumed models and costs.

\begin{table}[t]
\caption{Inspection designs for $n=50$. The common KL
divergence is $3.156519$; power is computed by
likelihood-ratio ordering with boundary randomization.}
\label{tab:design}
\begin{tabular}{lrr}
\hline
Allocation (early, late)& $G_{[5,10]}$ & Power at 0.05\\
\hline
$(50,0)$&0.066876&0.79115\\
$(0,50)$&0.008531&0.87220\\
$(3,47)$&0.002317&0.88971\\
\hline
\end{tabular}
\end{table}

\section{Concluding remarks}
A geometry underlying an information measure helps
reveal both what it captures and what it conceals.
The partial-matching approach associates experiments with
probability distributions whose distances from suitable
benchmarks measure information. When statistical
operations stochastically order these distributions,
changes in information are distances in this geometry.
For binary experiments, the common space of
matching-profile distributions places experiments with
equal relative entropy on the same Wasserstein sphere,
but not necessarily at the same point. Their separation
reveals differences in attainable testing risks that
relative entropy alone misses. The inspection study
shows how these differences can inform statistical
decisions.

Under the binary Blackwell comparison assumptions discussed in Section~\ref{sec:relative}, the agreement result also has a decision-theoretic interpretation: distinct profiles of equal relative entropy correspond to Blackwell-incomparable experiments.

The results for finite chains show that successive refinements and successive processing operations admit a common optimal potential and additive distances. This suggests investigating more general paths of statistical operations, including limits of refinement or processing sequences and the extent to which continuous paths in the distributional geometry can be realized by statistical experiments. Of interest is not only how much information is acquired or lost, but also how the corresponding distributions move within the characterized geometry.

Another avenue concerns information projections. Of interest is whether distributions that attain, or approximately attain, the minimum of relative entropy have similar matching profiles. Where they do not, their geometric separation may be informative about the sensitivity of statistical procedures to the choice of an exact or approximate solution. Although the profile geometry does not distinguish every feature of the underlying probability distributions, it retains features that are relevant to binary statistical decisions. Investigating how this geometry can inform the analysis of information projections and other statistical optimization problems is a topic for further work.

\end{document}